\documentclass[11pt]{article}
\usepackage{amsfonts}
\usepackage{latexsym,amssymb,amsmath,graphics,cite,arydshln}
\usepackage{tikz}
\usepackage{fancyhdr}
\usepackage{color}

\usepackage{multirow} 
\usepackage{xcolor}
\usepackage{amssymb}
\usepackage{geometry}
\usepackage{lipsum}
\usepackage{enumerate}
\usepackage{xcolor}
\usepackage{amsmath,amssymb}

\newcommand{\ignore}[1]{}

\begin{document}
\newcommand{\qed}{\hphantom{.}\hfill $\Box$\medbreak}
\newcommand{\proof}{\noindent{\bf Proof \ }}

\newtheorem{theorem}{Theorem}[section]
\renewcommand{\theequation}{\thesection.\arabic{equation}}
\newtheorem{lemma}[theorem]{Lemma}
\newtheorem{corollary}[theorem]{Corollary}
\newtheorem{example}[theorem]{Example}
\newtheorem{remark}[theorem]{Remark}
\newtheorem{definition}[theorem]{Definition}
\newtheorem{construction}[theorem]{Construction}
\newtheorem{fact}[theorem]{Fact}
\newtheorem{proposition}[theorem]{Proposition}
\newtheorem{conjecture}[theorem]{Conjecture}

\title{ Proof of a Conjecture of Tokushige on Cross-$2$-intersecting Families 
}

\author{{\small Jingjun Bao$^1$, Lijun Ji$^2$, Qing Xiang$^3$\thanks{Corresponding author.} } \\
{\small $^1$ School of Mathematics and Statistics, Ningbo University, Ningbo 315211, P. R. China}\\
{\small $^2$ Department of Mathematics, Soochow University, Suzhou 215006, P. R. China}\\
{\small $^3$ Department of Mathematics and Shenzhen International Center of Mathematics,} \\ {\small Southern University of Science and Technology, Shenzhen 518055, China}\\
 {\small E-mail:  \ baojingjun@hotmail.com;  jilijun@suda.edu.cn; xiangq@sustech.edu.cn} 
}

%
\date{}
\maketitle

\begin{abstract}
Two families \(\mathcal{A}\) and \(\mathcal{B}\) of sets are called \emph{cross-\(t\)-intersecting} if \(|A \cap B| \geq t\) for all \(A \in \mathcal{A}\) and \(B \in \mathcal{B}\). A central problem in extremal set theory is to determine the maximum possible product \(|\mathcal{A}||\mathcal{B}|\) under such cross-\(t\)-intersecting conditions. In this paper, we prove the following result in the case when \(t =2\): Let $m,n\ge 2$ be integers, and let \(k\geq \ell \geq 2\). If \(\mathcal{A}\subseteq \binom{[n]}{k}\) and \(\mathcal{B} \subseteq \binom{[m]}{\ell}\) are cross-\(2\)-intersecting families and \(\min\{m,n\} \geq 3(k-1)\),  then \[|\mathcal{A}||\mathcal{B}|\leq \binom{n-2}{k-2}\binom{m-2}{\ell-2}.\] Furthermore, we provide a complete characterization of the extremal families that attain this bound. Tokushige's conjecture was previously proved for all \(t\geq 3\). The only remaining unsettled case is when \(t=2\). Our result confirms a more general form of the conjecture in the case when \(t=2\); and thus completes the proof of Tokushige's conjecture on cross-\(t\)-intersecting uniform families. 

\vspace{0.1in}

\smallskip
\end{abstract}

\section{Introduction}
Let \(n\), \(k\) and \(t\) be positive integers such that \(t \leq k \leq n\). As usual, we denote the set \(\{1, \ldots, n\}\) by \([n]\) and use \(2^{[n]}\) to denote its power set. A nonempty subset \(\mathcal{F}\) of \(2^{[n]}\) is called \(k\)-{\em uniform} if its elements all have size \(k\). For any finite set \(D\), we use \(\binom{D}{k}\) to denote the collection of all \(k\)-element subsets of \(D\). We say that \(\mathcal{F} \subset 2^{[n]}\) is a \(t\)-{\em intersecting family} if \(|A\cap B|\geq t\) for all \(A,B\in\mathcal{F}\). A \(1\)-intersecting family is simply referred to as an intersecting family. The Erd\H{o}s–Ko–Rado theorem is one of the central results in extremal combinatorics.

\begin{theorem}[Erd\H{o}s–Ko–Rado Theorem \cite{EKR1961}]\label{EKR}
Let \(k\), \(n\) and \(t\) be positive integers such that \(t \leq k \leq n\). If \(\mathcal{F}\subseteq\binom{[n]}{k}\) is \(t\)-intersecting, then there is a constant $n_0(k,t)$ such that for \(n\geq n_{0}(k,t)\), the following inequality holds. \[|\mathcal{F}|\leq\binom{n - t}{k - t}.\]
\end{theorem}

For fixed positive integers \(k, t\) with \(t \leq k\), we use  \(N_{0}(k,t)\) to denote the smallest possible value of \(n_{0}(k,t)\) in Theorem \ref{EKR}. For the case when \(t = 1,\) it was shown in \cite{EKR1961} that \(N_{0}(k,1)=2k\). For \(t\geq 1,\) the value of \(N_{0}(k,t)\) is given by \(N_{0}(k,t)=(t + 1)(k - t+1)\).  This result  was established by Frankl \cite{F1978} for \(t\geq15\) and by Wilson \cite{W1984} for all \(t\).

Let \(r\) be an integer such that \(0\leq r\leq\frac{n - t}{2}\). Define the following \(k\)-uniform family 
\[\mathcal{F}(n,k,t,r):=\left\{A\in\binom{[n]}{k}:|A\cap[t + 2r]|\geq t + r\right\}.\] 
It is clear that \(\mathcal{F}(n,k,t,r)\) is a \(t\)-intersecting family, since for any $A, B \in \mathcal{F}(n,k,t,r)$, we have \(|A\cap B|\geq|A\cap[t + 2r]|+|B\cap[t + 2r]|-(t + 2r)\geq t\). Frankl \cite{F1978} conjectured that if \(\mathcal{F}\) is a \(t\)-intersecting subfamily of \(\binom{[n]}{k}\), then \[|\mathcal{F}|\leq\max_{0\leq r\leq(n - t)/2}|\mathcal{F}(n,k,t,r)|.\]

This conjecture was partially proved by Frankl and Füredi \cite{FF1986}, and later proved completely by Ahlswede and Khachatrian \cite{AK1997}.

\begin{theorem}[Ahlswede and Khachatrian \cite{AK1997}]\label{AK97}
Let \(n, k, t\) be positive integers such that \(t \leq k \leq n\). Let \(\mathcal{F}\) be a \(t\)-intersecting \(k\)-uniform family of subsets of \([n]\).
\begin{itemize}
\item[(i)] If \((k - t + 1)(2+\frac{t - 1}{r+1})<n<(k - t + 1)(2+\frac{t - 1}{r})\) for some nonnegative integer \(r\), then \(|\mathcal{F}|\leq|\mathcal{F}(n,k,t,r)|\) and the equality holds if and only if \(\mathcal{F}=\mathcal{F}(n,k,t,r)\) up to isomorphism.
\item[(ii)] If \((k - t + 1)(2+\frac{t - 1}{r+1})=n\) for some nonnegative integer \(r\), then \(|\mathcal{F}|\leq|\mathcal{F}(n,k,t,r)| = |\mathcal{F}(n,k,t,r + 1)|\) and the equality holds if and only if \(\mathcal{F}=\mathcal{F}(n,k,t,r)\) or \(\mathcal{F}(n,k,t,r + 1)\) up to isomorphism.
\end{itemize}
\end{theorem}

Let \(\mathcal{A}\) and \(\mathcal{B}\) be two families of subsets of \([n]\). They are called {\em cross-\(t\)-intersecting} if \(|A\cap B|\geq t\) for all \(A\in\mathcal{A}\) and \(B\in\mathcal{B}\). In the special case where \(t = 1,\) we say that \(\mathcal{A}\) and \(\mathcal{B}\) are {\em cross-intersecting}. The cross-\(t\)-intersecting property can be seen as a natural generalization of the \(t\)-intersecting property, as the two properties coincide when \(\mathcal{A}=\mathcal{B}\). 

Now, consider cross-\(t\)-intersecting families \(\mathcal{A}\subseteq \binom{[n]}{k}\) and \(\mathcal{B}\subseteq \binom{[n]}{\ell}\). We say that these families are {\em maximum} if there do not exist cross-\(t\)-intersecting families \(\mathcal{A}_{1}\subseteq \binom{[n]}{k}\) and \(\mathcal{B}_{1}\subseteq \binom{[n]}{\ell}\) such that  \(|\mathcal{A}||\mathcal{B}|<|\mathcal{A}_{1}||\mathcal{B}_{1}|\). Similarly, we say that \(\mathcal{A}\) and \(\mathcal{B}\) are {\em maximal} if there do not exist cross-\(t\)-intersecting families \(\mathcal{A}\subseteq \mathcal{A}_{1} \subset {[n]\choose k}$ and $\mathcal{B}\subseteq \mathcal{B}_{1} \subset {[n]\choose \ell}\) such that  \(|\mathcal{A}||\mathcal{B}|<|\mathcal{A}_{1}||\mathcal{B}_{1}|\). 

The study of possible maximum sizes of pairs of cross-intersecting families is one of the central problems of extremal set theory. In 1986, Pyber \cite{P1986} employed the method of cyclic permutations to extend the Erd\H{o}s–Ko–Rado theorem to the cross-intersecting case.

\begin{theorem}[Pyber \cite{P1986}]\label{P86}
Let \(n, k, \ell\) be positive integers such that \(\ell \leq  k \leq n\). Suppose that \(\mathcal{A}\subseteq\binom{[n]}{k}\) and \(\mathcal{B}\subseteq\binom{[n]}{\ell}\) are cross-intersecting families.
\begin{itemize}
\item[{\rm (1)}] If \(n\geq2k+\ell-2\), then \(|\mathcal{A}||\mathcal{B}|\leq\binom{n - 1}{k - 1}\binom{n - 1}{\ell - 1}\).
\item[{\rm (2)}] If \(k=\ell\) and \(n\geq 2k\), then \(|\mathcal{A}||\mathcal{B}|\leq\binom{n - 1}{k - 1}^2\).
\end{itemize}
\end{theorem}

For \(k> \ell,\) the lower bound on \(n\) in (1) of Theorem \ref{P86} turns out not to be sharp. In 1989, Matsumoto and Tokushige \cite{MT1989} derived a sharper result.

\begin{theorem}[Matsumoto and Tokushige \cite{MT1989}]
Let \(n, k, \ell\) be positive integers such that \(n\geq 2k \geq 2\ell\). If \(\mathcal{A}\subseteq\binom{[n]}{k}\) and \(\mathcal{B}\subseteq\binom{[n]}{\ell}\) are cross-intersecting, then \(|\mathcal{A}||\mathcal{B}|\leq\binom{n - 1}{k - 1}\binom{n - 1}{\ell - 1}\); equality holds if and only if \(\mathcal{A}=\left\{A\in\binom{[n]}{k}:x\in A\right\}\) and \(\mathcal{B}=\left\{B\in\binom{[n]}{\ell}:x\in B\right\}\) for some fixed element \(x\in[n]\).
\end{theorem}

Gromov \cite{G2010} found an application of these inequalities to geometry. For the general cross-\(t\)-intersecting case, Tokushige \cite{T2010} used a combinatorial method to derive an analogous result for cross-\(t\)-intersecting families, and 
in 2013, Tokushige \cite{T2013} further refined this result by using the eigenvalue method to improve the lower bound on \(n\) from $n>2tk$ to $\frac{k}{n}<1-\frac{1}{\sqrt[t]{2}}$. The detailed statement is given below.

\begin{theorem}[Tokushige \cite{T2013}]\label{T13}
Let \(n, k, t\) be positive integers such that \(t \leq k \leq n\) and \(\frac{k}{n}<1-\frac{1}{\sqrt[t]{2}}\). If \(\mathcal{A}\subseteq\binom{[n]}{k}\) and \(\mathcal{B}\subseteq\binom{[n]}{k}\) are cross-\(t\)-intersecting, then \(|\mathcal{A}||\mathcal{B}|\leq\binom{n - t}{k - t}^2\). Moreover, the equality holds if and only if \(\mathcal{A}=\mathcal{B}=\left\{F\in\binom{[n]}{k}:T\subset F\right\}\) for some \(t\)-subset \(T\) of \([n]\).
\end{theorem}

In the same paper \cite{T2013}, Tokushige conjectured that the lower bound on \(n\) in Theorem \ref{T13} could be improved to \(n\geq(t + 1)(k - t + 1)\). In 2014, Frankl, Lee, Siggers and Tokushige \cite{FLST2014} verified this  conjecture under the extra assumptions that \(t\geq14\) and \(n\geq(t + 1)k\). In the same year, Borg \cite{B2014} independently confirmed the conjecture for sufficiently large \(n\). More recently, Zhang and Wu \cite{ZW2025} used shifting techniques and generating set analysis to confirm the conjecture for $t\geq 3.$ Also in 2025, Tanaka and Tokushige \cite{TT2025} used the semidefinite programming method to resolve the case $t=2.$

In 2013, Tokushige \cite{T2013} proposed a conjecture concerning the lower bound on \(n\) under which uniform cross-\(t\)-intersecting families satisfy an extremal inequality. 
\begin{conjecture}[Tokushige \cite{T2013}]\label{TC13}
Let \(k\geq \ell\geq t\geq 1\) and \(n\geq (t+1)(k-t+1)\). Suppose that two families \(\mathcal{A}\subseteq\binom{[n]}{k}\) and \(\mathcal{B}\subseteq\binom{[n]}{\ell}\) are cross-\(t\)-intersecting. Then \(|\mathcal{A}||\mathcal{B}|\leq\binom{n - t}{k - t}\binom{n - t}{\ell - t}\).
\end{conjecture}
Note that the bound on \(n\) in Conjecture~\ref{TC13} cannot be relaxed to \(n\ge 2k-1\) when \(t=1\). Specifically, for \(t=1\), \(\ell=k-1\), and \(n=2k-1\), the inequality fails; see \cite{T2013} for a counterexample. Since this parameter setting falls outside the hypothesis \(n\ge (t+1)(k-t+1)=2k\), it does not disprove Conjecture~\ref{TC13} as stated, but rather demonstrates the sharpness of the lower bound on \(n\) in this boundary case.

In 2016, Borg \cite{B2016} verified the conjecture under the stronger assumptions that \(n\geq (t + 4)(k-t)+\ell-1\) and established the following more general result.

\begin{theorem}[Borg \cite{B2016}]
Let \(m, n, k, \ell, t\) be positive integers such that \(1\leq t\leq \ell\leq k\),\ \(\ell\leq m\),\ \(k\leq n\) and \(\min\{m,n\}\geq(t + 4)(k-t)+\ell-1\). If \(\mathcal{A}\subseteq\binom{[n]}{k}\) and \(\mathcal{B}\subseteq\binom{[m]}{\ell}\) are cross-\(t\)-intersecting, then \(|\mathcal{A}||\mathcal{B}|\leq\binom{m - t}{\ell- t}\binom{n - t}{k - t}\).
\end{theorem}
Note that in the precise expression of Borg's result, the condition on \(\min\{m,n\}\) is improved from \((t + 4)(k- t)+ \ell- 1\) to \((t + 2)(k-t)+ \ell- 1\) as \(t\) increases from \(1\) to \(7\). In 2025, He et al. \cite{HLWZ2026} employed shifting techniques and generating set analysis to confirm this conjecture for $t\geq 3.$ 
More recently, the first two authors \cite{BJ2025} used the generating set method to refine the aforementioned lower bound established by Borg. They relaxed the condition on \( \min\{m, n\}\) from \((t + 2)(k-t)+ \ell- 1\) to \((t+1)(k-t+1)\) for \(t\geq 3\). 

\begin{theorem}[Bao and Ji \cite{BJ2025}]
Let \(n, m, \ell, k, t\) be positive integers such that \(3\leq t\leq \ell\leq k\) and \(\min\{m, n\} \geq(t+1)(k-t+1)\). If \(\mathcal{A}\subseteq\binom{[n]}{k}\) and \(\mathcal{B}\subseteq\binom{[m]}{\ell}\) are two cross-\(t\)-intersecting families, then \(|\mathcal{A}||\mathcal{B}|\leq\binom{n-t}{k-t}\binom{m-t}{\ell-t}\). Moreover, the equality holds if and only if one of the following holds: 
\begin{itemize}
\item[{\rm (1)}]\(\mathcal{A}=\left\{A \in \binom{[n]}{k} : T \subset A \right\}\) and \(\mathcal{B}=\left\{B \in \binom{[m]}{\ell} : T \subset B \right\}\) for some \(t\)-element subset \(T\);
\item[{\rm (2)}] \(n=m=(t+1)(k-t+1),\ k=l\) and \(\mathcal{A}=\mathcal{B}=\left\{A \in \binom{[n]}{k} :  |A \cap T| \geq t+1\right\}\) for some \((t+2)\)-element subset \(T\).
\end{itemize}
\end{theorem}

More recently, Chen et al. \cite{CLWZ2025} also used the generating set method to verify Conjecture \ref{TC13} in the case when $t=2$ but with the assumption that  $n\geq 3.38k$. In this paper, we prove  Conjecture \ref{TC13} completely in the case when \(t=2\). Our main result is stated below.

\begin{theorem}\label{TM}
Let \(n, m, \ell, k\) be positive integers such that \(2\leq \ell\leq k\) and \(\min\{m, n\} \geq3(k-1)\). If \(\mathcal{A}\subseteq\binom{[n]}{k}\) and \(\mathcal{B}\subseteq\binom{[m]}{\ell}\) are two cross-\(2\)-intersecting families, then \(|\mathcal{A}||\mathcal{B}|\leq\binom{n-2}{k-2}\binom{m-2}{\ell-2}\); moreover, equality holds if and only if one of the following holds: 
\begin{itemize}
\item[{\rm (1)}]\(\mathcal{A}=\left\{A \in \binom{[n]}{k} : T \subset A \right\}\) and \(\mathcal{B}=\left\{B \in \binom{[m]}{\ell} : T \subset B \right\}\) for some \(2\)-element subset \(T\);
\item[{\rm (2)}] \(n=m=3(k-1),\ k=\ell\) and \(\mathcal{A}=\mathcal{B}=\left\{A \in \binom{[n]}{k} :  |A \cap T| \geq 3\right\}\) for some \(4\)-element subset \(T\).
\end{itemize}
\end{theorem}

The first two authors \cite{BJ2025} used the shift operator in conjunction with the generating set method to handle the case where \(t\ge 3\). For the case where  \(t=2\), however, the corresponding key inequalities fail to hold. In this paper, we apply the shift operator to transform the families into left‑compressed ones. By combining the generating set method with refined estimates for the up-shadows and by further strengthening these estimates for special families, we derive five key inequalities. These inequalities yield the desired lower bound and characterize the extremal families. The techniques developed here are also applicable to other extremal set problems, including the  maximization of the product and the sum of the sizes of cross‑intersecting families. The remainder of the paper is organized as follows. Section 2 introduces the necessary definitions and fundamental properties of the methods used. Section 3 presents the five crucial inequalities. Section 4 then provides a complete proof of our main result.  

\section{Preliminaries}
Let $\mathcal{A}$ be a family of $k$-element subsets of $[n]$. That is, $\mathcal{A}\subseteq {[n]\choose k}$.  For $i,j\in[n]$ and $A\in\mathcal{A}$, define 
\[
S_{ij}(A)= 
\begin{cases}
(A\backslash\{j\})\cup\{i\}, & \text{if } j\in A, i\notin A,(A\backslash\{j\})\cup\{i\}\notin \mathcal{A}; \\
A, & \text{otherwise,}
\end{cases}
\]
and set $S_{ij}(\mathcal{A}) = \{S_{ij}(A):A\in\mathcal{A}\}$ correspondingly. The procedure to obtain $S_{ij}(\mathcal{A})$ from $\mathcal{A}$ is called the {\em shift operation}, which was first introduced in \cite{EKR1961} (see also \cite{F1987}). We observe that $S_{ij}(\mathcal{A})$ has the same cardinality as $\mathcal{A}$ and is also $k$-uniform. We say that $\mathcal{A}$ is {\em left-compressed} if $S_{ij}(\mathcal{A})=\mathcal{A}$ for all ordered pairs $(i,j)$ with $1\leq i < j\leq n$. The following fact is well-known. 

\begin{fact}[\cite{F1987}] \label{lcl}
Let $\mathcal{A}$ and $\mathcal{B}$ be two families of subsets of $[n]$. If $\mathcal{A}$ and $\mathcal{B}$ are cross-$t$-intersecting, then $S_{i,j}(\mathcal{A})$ and $S_{i,j}(\mathcal{B})$ are cross-$t$-intersecting with $|S_{i,j}(\mathcal{A})| = |\mathcal{A}|$ and $|S_{i,j}(\mathcal{B})| = |\mathcal{B}|$.
\end{fact}

For a subset $E$ of $[n]$, we define 
{\small \[s^{+}(E)=\max\{i:i\in E\},\ \mathcal{U}(E)=\{A\subseteq[n]:E\subseteq A\}, \ \mathcal{D}(E)=\left\{B\in\binom{[n]}{k}:B\cap[s^{+}(E)] = E\right\}.\] }
For a family $\mathcal{E}\subseteq 2^{[n]},$ we extend these notations by 
{\small \[s^{+}(\mathcal{E})=\max\{s^{+}(E):E\in\mathcal{E}\},\   \mathcal{U}(\mathcal{E})=\bigcup_{E\in\mathcal{E}}\mathcal{U}(E), \ \mathcal{D}(\mathcal{E})=\bigcup_{E\in\mathcal{E}}\mathcal{D}(E).\] } 
Let $\emptyset\neq \mathcal{F}\subset \binom{[n]}{k}$. A family $g(\mathcal{F})\subseteq\bigcup_{i\leq k}\binom{[n]}{i}$ is called a {\em generating set} of $\mathcal{F}$ if 
{\small \[\mathcal{U}(g(\mathcal{F}))\cap\binom{[n]}{k}=\mathcal{F}.\]}
Clearly, $\mathcal{F}$ itself is a generating set of itself. Hence the set of all generating sets of $\mathcal{F}$ is nonempty and will be denoted by $G(\mathcal{F})$. The notion of a generating set of a $k$-uniform family was first introduced in \cite{AK1997} (see also \cite{AK1996}). For a generating set $g(\mathcal{F})\in G(\mathcal{F})$, let $g_{*}(\mathcal{F})$ be the set of all minimal elements of $g(\mathcal{F})$ with respect to set inclusion. Note that $g_{*}(\mathcal{F})$ is also a generating set for $\mathcal{F}$. Define
\(G_{*}(\mathcal{F})=\{g(\mathcal{F})\in G(\mathcal{F}):g(\mathcal{F}) = g_{*}(\mathcal{F})\}.\) Clearly, $G_{*}(\mathcal{F})\neq \emptyset$. Take any $g(\mathcal{F})\in G_{*}(\mathcal{F})$ and set 
\[s = s^{+}(g(\mathcal{F})).\]
Then define
{\small \[g^{*}(\mathcal{F})=\{E\in g(\mathcal{F}):s\in E\},\ g_{i}^{*}(\mathcal{F})=\{E\in g^{*}(\mathcal{F}):|E| = i\ {\rm for}\ 1\leq i\leq s\}\]}
and 
{\small \[g_{i}^{*}(\mathcal{F})'=\{E\backslash\{s\}:E\in g_{i}^{*}(\mathcal{F})\}.\] }

Below we illustrate these concepts with an example.
\begin{example}
Let $n\geq t+2r$ and set {\small 
\[
\mathcal{F}:=\left\{A\in\binom{[n]}{k} :~ |A\cap[t+2r]|\geq t+r\right\}.
\]}
A generating set \(g(\mathcal{F})\) of \(\mathcal{F}\) can be chosen as
{\small 
\[
g(\mathcal{F}):=\left\{B\subseteq[t+2r] :~ |B|\geq t+r\right\}.
\]}
Then we have
{\small 
\[
g_{*}(\mathcal{F})=\left\{D\subseteq[t+2r] :~ |D|=t+r\right\},\ s = s^{+}\bigl(g_{*}(\mathcal{F})\bigr)=t+2r.
\]}
Furthermore, 
{\small 
\[
g^{*}(\mathcal{F})=\Bigl\{E\cup\{t+2r\} :~ E\subseteq[t+2r-1],\ |E|=t+r-1\Bigr\},\]}
{\small 
\[ g_{t+r}^{*}(\mathcal{F})'=\Bigl\{F\subseteq[t+2r-1] :~ |F|=t+r-1\Bigr\}\] }
 while \(g_{i}^{*}(\mathcal{F})'= \emptyset\ {\rm for}\ i\neq t+r. \)
\end{example}

 From \cite{AK1997}, we know that generating sets have the following properties. 
\begin{lemma}[Ahlswede and Khachatrian \cite{AK1997}]\label{AKGS}
Let \(\mathcal{F}\) be a left-compressed \(t\)-intersecting subfamily of \(\binom{[n]}{k}\). Set
\( s:=\min\{s^{+}(h):h\in G_{*}(\mathcal F)\}. \) Let \(g(\mathcal F)\) consist of all inclusion minimal sets \(E\subseteq[s]\) with \(|E|\le k\) such that \( U(E)\cap\binom{[n]}{k}\subseteq\mathcal F. \) Then the following statements hold. 
\begin{enumerate}[(i)]
    \item If \(n > 2k - t\), then \(|E_1 \cap E_2| \geq t\) for all \(E_1, E_2 \in g(\mathcal{F})\).

    \item For \(1 \leq i < j \leq s\) and \(E \in g(\mathcal{F})\), one has either \(S_{ij}(E) \in g(\mathcal{F})\) or \(F \subset S_{ij}(E)\) for some \(F \in g(\mathcal{F})\).

    \item \(\mathcal{F}\) is a disjoint union \(\mathcal{F} = \bigsqcup_{E \in g(\mathcal{F})} \mathcal{D}(E)\).

    \item If \(\mathcal{F}\) is maximal (there does not exist a \(t\)-intersecting family \(\mathcal{F}_1\) of \(\binom{[n]}{k}\) such that \(\mathcal{F}\subsetneq \mathcal{F}_1\)), then for any \(E_1, E_2 \in g^{*}(\mathcal{F})\) with \(|E_1 \cap E_2| = t\), we necessarily have \(|E_1| + |E_2| = s + t\) and \(E_1 \cup E_2 = [s]\). Furthermore, if \(g^{*}_{i}(\mathcal{F}) \neq \emptyset\), then \(g^{*}_{s + t - i}(\mathcal{F}) \neq \emptyset\) and for any \(E_1 \in g^{*}_{i}(\mathcal{F})\), there exists \(E_2 \in g^{*}_{s + t - i}(\mathcal{F})\) with \(|E_1 \cap E_2| = t\) and \(E_1 \cup E_2 = [s]\).

    \item If \(g^{*}_{i}(\mathcal{F}) \neq \emptyset\) and \(2i\ne s+t\), then \(\mathcal{F}_1 = \mathcal{F} \cup \mathcal{D}(g^{*}_{i}(\mathcal{F})) \setminus \mathcal{D}(g^{*}_{s + t - i}(\mathcal{F}))\) is also a \(t\)-intersecting subfamily of \(\binom{[n]}{k}\) with
    \[
    |\mathcal{F}_1| = |\mathcal{F}| + |g^{*}_{i}(\mathcal{F})| \binom{n - s}{k - i + 1} - |g^{*}_{s + t - i}(\mathcal{F})| \binom{n -s}{k + i -s - t}.
    \]
\end{enumerate}
\end{lemma}

Let \(\mathcal{A}\subseteq \binom{[n]}{k}\) and \(\mathcal{B}\subseteq \binom{[m]}{\ell}\) be two cross-$t$-intersecting families. For $\min\{m, n\}>k+\ell-t$, it is straightforward to verify that $\mathcal{A}$ and $\mathcal{B}$ are cross-$t$-intersecting if and only if $g(\mathcal{A})$ and $g(\mathcal{B})$ are cross-$t$-intersecting for all $g(\mathcal{A})\in G(\mathcal{A})$ and $g(\mathcal{B})\in G(\mathcal{B})$. By applying the shift operations if necessary, we may assume without loss of generality that both $\mathcal{A}$ and $\mathcal{B}$ are left-compressed. Zhang and Wu \cite{ZW2025} obtained properties for the generating sets of families $\mathcal{A}, \mathcal{B} \subseteq \binom{[n]}{k}$. In a similar vein, the first two authors derived the following result. However, the minimality property of the generators was omitted in their description; we restate it here and provide a complete proof. 

\begin{lemma}\label{lemkl}
Let \(\mathcal A\subseteq\binom{[n]}{k}\) and \(\mathcal B\subseteq\binom{[m]}{\ell}\) be two maximal left-compressed cross-\(t\)-intersecting families with \(\min\{m,n\}>k+\ell-t\). Set \( s:=\min_{\substack{h({\mathcal A})\in G_*(\mathcal A)\\ h({\mathcal B})\in G_*(\mathcal B)}} \max\{s^+(h({\mathcal A})),s^+(h({\mathcal B}))\}. \) Let \(g(\mathcal A)\) be the collection of all inclusion minimal sets \(E\subseteq[s]\cap[n]\) with \(|E|\le k\) such that \( \mathcal U(E)\cap\binom{[n]}{k}\subseteq\mathcal A. \) Define \(g(\mathcal B)\) analogously, with \((\mathcal A,n,k)\) replaced by \((\mathcal B,m,\ell)\). Then the following statements hold.
\begin{enumerate}[(i)]
    \item For $1\leq i<j\leq s$, $\mathcal{F}\in\{\mathcal{A},\mathcal{B}\}$ and $E\in g(\mathcal{F})$, one has either $S_{ij}(E)\in g(\mathcal{F})$ or $F\subset S_{ij}(E)$ for some $F\in g(\mathcal{F})$.
    \item For $t\leq i\leq k$, $g_{i}^{*}(\mathcal{A})\neq\emptyset$ if and only if $g_{s + t - i}^{*}(\mathcal{B})\neq\emptyset$. Furthermore, for each $E\in g_{i}^{*}(\mathcal{A})$, there exists $F\in g_{s + t - i}^{*}(\mathcal{B})$ such that $|E\cap F| = t$ and $E\cup F=[s]$.
    \item If $g_{i}^{*}(\mathcal{A})\neq\emptyset$, then $\mathcal{A}_{1}=\mathcal{A}\cup \mathcal{D}(g_{i}^{*}(\mathcal{A})')\subseteq \binom{[n]}{k}$ and $\mathcal{B}_{1}=\mathcal{B}\setminus \mathcal{D}(g_{s + t - i}^{*}(\mathcal{B}))\subseteq \binom{[m]}{\ell}$ are also cross-$t$-intersecting families with 
    \[|\mathcal{A}_{1}|=|\mathcal{A}|+|g_{i}^{*}(\mathcal{A})|\binom{n - s}{k - i+1}\quad\text{and}\quad|\mathcal{B}_{1}|=|\mathcal{B}|-|g_{s + t - i}^{*}(\mathcal{B})|\binom{m-s}{\ell + i - s - t}.\]
\end{enumerate} 
\end{lemma} 

\begin{proof}
For \textup{(i)}, let \(E\in g(\mathcal A)\), \(j\in E\), \(i\notin E\), \(i<j\). Let \(X\in\binom{[n]}{k}\) satisfy \(S_{ij}(E) \subseteq X\). If \(j\in X\), then \(E\subseteq X\), so \(X\in\mathcal A\). Otherwise \((X\setminus\{i\})\cup\{j\}\) contains \(E\), and left-compression gives \(X\in\mathcal A\). Thus every \(k\)-set containing \(S_{ij}(E)\) belongs to \(\mathcal A\), so \(S_{ij}(E)\) contains a member of \(g(\mathcal A)\). This proves \textup{(i)} for \(\mathcal A\), and the same argument applies to \(\mathcal B\). 

For \textup{(ii)}, the choice of \(s\) ensures that every \(X\in\mathcal A\) contains a member \(E\in g(\mathcal A)\) with \(E\subseteq[s]\). Conversely, by definition, every \(k\)-set containing a member of \(g(\mathcal A)\) belongs to \(\mathcal A\). Hence \(g(\mathcal A)\in G_*(\mathcal A)\), and similarly \(g(\mathcal B)\in G_*(\mathcal B)\). Since \(\min\{m,n\}>k+\ell-t\), the observation preceding the lemma shows that these two generating sets are cross-\(t\)-intersecting. For any \(E\in g(\mathcal A)\) with \(s\in E\) and set \(E'=E\setminus\{s\}\). By the inclusion minimality of \(g(\mathcal A)\), there exists a \(k\)-set \(X\supseteq E'\) with \(X\notin\mathcal A\). By maximality, there is \(Y\in\mathcal B\) with \(|X\cap Y|<t\). Choose \(F\in g(\mathcal B)\) with \(F\subseteq Y\). Then \(|E'\cap F|<t\), whereas \(|E\cap F|\ge t\) by cross-\(t\)-intersection; hence \(s\in E\cap F\) and \(|E\cap F|=t\). We claim that every such pair satisfies \(E\cup F=[s]\). If \(a\in[s]\setminus(E\cup F)\), then by \textup{(i)} there exists \(G\in g(\mathcal A)\) with \( G\subseteq (E\setminus\{s\})\cup\{a\}.\) Consequently,
\[
|G\cap F|\le \bigl|((E\setminus\{s\})\cup\{a\})\cap F\bigr|=|(E\cap F)\setminus \{s\}|=|E\cap F|-1=t-1,
\]
contradicting the cross-\(t\)-intersecting property of the generating sets. Thus \(E\cup F=[s]\), and hence \(|F|=s+t-|E|\).

By symmetry, the same argument applies with \(\mathcal A\) and \(\mathcal B\) interchanged. Since \(s\) is minimal, at least one of \(g(\mathcal A)\) and \(g(\mathcal B)\) has a member containing \(s\), so the other does as well. Hence \( s^+(g(\mathcal A))=s^+(g(\mathcal B))=s,\) and taking \(|E|=i\) proves \textup{(ii)}.

To prove (iii), we first establish the cross-\(t\)-intersecting property. First, we show that every \(Y \in \mathcal{B}_1\) contains a member of \(g(\mathcal{B}) \setminus g_{s+t-i}^*(\mathcal{B})\). For \(Y \in \mathcal{B}_1\), choose \(F \in g(\mathcal{B})\) with \(F \subseteq Y\). If \(F \in g_{s+t-i}^*(\mathcal{B})\), then \(Y \notin \mathcal{D}(F)\), since \(Y \in \mathcal{B}_1\). As \(s^{+}(F) = s\), it follows that \(F \subsetneq Y \cap [s]\). Choose \(a \in (Y \cap [s]) \setminus F\). By (i), the set \((F \setminus \{s\}) \cup \{a\} \subseteq Y\) contains a set \(G \in g(\mathcal{B})\). Since \(s \notin G\), we have \(G \notin g_{s+t-i}^*(\mathcal{B})\). Thus every \(Y \in \mathcal{B}_1\) contains a member of \(g(\mathcal{B}) \setminus g_{s+t-i}^*(\mathcal{B})\). Consequently,  it suffices to prove that \(g_{i}^{*}(\mathcal{A})'\) and \(g(\mathcal{B})\setminus g_{s + t - i}^{*}(\mathcal{B})\) are cross-\(t\)-intersecting. Let \(A \in g_{i}^{*}(\mathcal{A})'\) and \(B \in g(\mathcal{B})\setminus g_{s + t - i}^{*}(\mathcal{B})\). If \(s \notin B\), then \(A \cup \{s\} \in g(\mathcal{A})\). Since \(g(\mathcal{A})\) and \(g(\mathcal{B})\) are cross-\(t\)-intersecting, it follows that \( |A \cap B| = |(A \cup \{s\}) \cap B| \ge t.\) If \(s \in B\), suppose for contradiction that \(|A \cap B| \le t - 1\). Then \(|(A \cup \{s\}) \cap B| = t\). By the union property proved in (ii), we have \((A \cup \{s\}) \cup B = [s]\), which implies \(B \in g_{s + t - i}^{*}(\mathcal{B})\), contradicting the choice of \(B\). Thus, \(|A \cap B| \ge t\).

Next, we prove the size formulas. For any \(E\in g_i^*(\mathcal A)\) and set \(E'=E\setminus\{s\}\). Then
\[
\mathcal D(E')\setminus\mathcal A
=\left\{X\in\binom{[n]}{k}: X\cap[s]=E'\right\}.
\]
By inclusion minimality, no member of \(g(\mathcal A)\) is contained in \(E'\). By \textup{(i)}, for every \(x\in[s]\setminus E'\), the set \(E'\cup\{x\}\) contains a member of \(g(\mathcal A)\). Since the set \(\mathcal D(E')\setminus\mathcal A\) are disjoint for distinct \(E'\), each \(E'\) contributes \(\binom{n-s}{k-i+1}\) new sets. For the other family, every \(F\in g_{s+t-i}^*(\mathcal B)\) has maximum element \(s\), \(\mathcal D(F)\) consists exactly of the \(\ell\)-sets \(Y\) with \(Y\cap[s]=F\) and each such \(F\) therefore removes \(\binom{m-s}{\ell+i-s-t}\) sets. Hence the two size formulas follow, completing the proof. \qed
\end{proof} 

In the following, we present a characterization of the extremal structures for cross-$t$-intersecting families, established by the first two authors. Although their original argument was formulated for a positive constant \(r\), it remains valid for nonnegative integers \(r\).

\begin{lemma}[Bao and Ji \cite{BJ2025}]\label{stl}
Let \(m, n, k, \ell, t, r\) be nonnegative integers such that \(t\geq 2, k\geq \ell \geq t+r\) and \(\min\{m, n\}\geq k+\ell-t+2\). Let \(i,j\in [\max \{ m, n\}] \) with \(i<j\). Let $\mathcal{A}\subseteq\binom{[n]}{k}$ and $\mathcal{B}\subseteq\binom{[m]}{\ell}$ be cross-$t$-intersecting families. Suppose there exists a \((t+2r)\)-element subset \(T\subset [\min\{m, n\}]\) such that \(S_{ij}(\mathcal{A})=\left\{A \in \binom{[n]}{k} : |A \cap T| \geq t+r \right\}\) and \(S_{ij}(\mathcal{B})=\left\{B \in \binom{[m]}{\ell} : |B \cap T| \geq t+r \right\}\). Then 
 \(\mathcal{A}=\left\{A \in \binom{[n]}{k} : |A \cap T'| \geq t+r \right\}\) and \(\mathcal{B}=\left\{B \in \binom{[m]}{\ell} : |B \cap T'| \geq t+r \right\}\) for some \((t+2r)\)-element subset \(T'\subset [\min\{m, n\}]\). 
\end{lemma}

\section{Proofs of some basic inequalities}

In this section, we prove the technical results, Lemmas \ref{IM1}-\ref{IM5}, which are crucial to our proof of Theorem \ref{TM}. 

For positive integers \(n, s, i\) and \(j\), we define
\begin{align*}
& S(n, s, i, j) = s(n-s+1)-i(j-i), \\ 
& T(n, s, i, j) = i(n-j-s+i+1)+(s-i)(j-i+1). 
\end{align*}	
We begin by analyzing the case \(6 \leq i\leq s-4\), for which we establish the following inequality.
\begin{lemma}\label{IM1}
Let $n, m, k, \ell, s$ and \(i\) be positive integers such that \(\min\{m,n\}\geq 3(k-1)\), \(k\geq \ell \geq 2\) and \(s+2-k \leq i\leq k\). If \(6 \leq i\leq s-4\), then
\begin{align*}
\frac{(m-\ell+2-i)(n-s-k+i)S(n,s,i,k)S(m,s,s+2-i,\ell)}{(m-s+1)(n-s+1)T(n,s,i,k)T(m,s,s+2-i,\ell)}>1,
\end{align*}
where $S(n,s,i,k)$ and $T(n,s,i,j)$ are defined as above.
\end{lemma}

\begin{proof} 
Set
\[
h(m,n,s,k,\ell,i)=(n-s-k+i)S(m,s,s+2-i,\ell)-(m-s+1)T(n,s,i,k)
\]
and
\[
H(m,n,s,k,\ell,i)=(m+2-\ell-i)S(n,s,i,k)-(n-s+1)T(m,s,s+2-i,\ell).
\]
It suffices to show that \(h(m,n,s,k,\ell,i)>0\) and \(H(m,n,s,k,\ell,i)>0\). 

Since \(n\geq3(k-1)\) and \(s> i\), we have 
\begin{align*}
\frac{\partial h}{\partial \ell}(m, n, s, k, \ell, i)&=-(n-s-k+i)(s+2-i)\\
&\leq -(s+2-i)\big(3(k-1)-s-k+i\big)\\
&=-(s+2-i)\big((i+k-s-2)+k-1\big)\\
&<0,
\end{align*}
where the last inequality follows from the condition \(i+k\geq s+2\). Thus, \(h(m, n, s, k, \ell, i)\) is a decreasing function in $\ell$, and it follows that 
\[h(m,n,s,k,\ell,i)\geq h(m,n,s,k,k,i).\]
Moreover, since \(n\geq 3(k-1)\), \(k\geq i\) and \(i+k\geq s+2\), it follows that 
\begin{equation}\label{3-0}
\begin{aligned}
n-s+1 \geq 3(k-1)-k-i+3=2k-i>0.
\end{aligned}
\end{equation}
This implies that 
\begin{align*}
\frac{\partial H}{\partial \ell}(m, n, s, k, \ell, i)&=-2(i-2)(n-s+1)+(k-i)i\\
&\leq -2(i-2)\big(2k-i\big)+(k-i)i\\
&= -2(i-2)k-(i-4)(k-i)\\
&<0.
\end{align*}
Thus, \(H(m, n, s, k, \ell, i)\) is also a decreasing function in $\ell$, which implies
\[H(m,n,s,k,\ell,i)\geq H(m,n,s,k,k,i).\]
Therefore, to complete the proof, it suffices to show that
\begin{equation}\label{3-01}
\begin{aligned}
h(m, n, s, k, k, i)>0\ {\rm and}\ H(m, n, s, k, k, i)>0,
\end{aligned}
\end{equation}
under the assumptions \(\min\{m, n\} \geq 3(k-1)\) and \(\max\{6, s+2-k\} \leq i \leq \min\{s-4, k\}\). 

Since \(k \geq 3\) and \( m\geq 3(k-1)\), we have  
\begin{align*}
\frac{{\partial}^2 h}{\partial s^2}(m, n, s, k, k, i)&=-2(m-2k+4) \leq -2\big(3(k-1)-2k+4\big) = -2(k+1) <0. 
\end{align*}
Hence, $h(m, n, s, k, k, i)$ is a concave in $s$. Similarly, 
\begin{align*}
\frac{{\partial}^2 H}{\partial s^2}(m, n, s, k, k, i)=-2(i-3)<0, 
\end{align*}
so $H(m, n, s, k, k, i)$ is also concave in $s$.

We prove the desired positivity by reducing the parameter range. For $i>\frac{s+2}{2}$, we have $\frac{s+2}{2}< i\leq \min\{k,s-4\}$. Using the symmetry \(h(n,m,s,k,k,s+2-i)=H(m,n,s,k,k,i)\), the inequality
\[h(m, n, s, k, k, i)>0\ {\rm for}\ \min\{m, n\} \geq3(k-1),\  {\rm and}\ \frac{s+2}{2} \leq i \leq \min\{k, s-4\}\]
is transformed into 
\[H(n, m, s, k, k, i)>0\ {\rm for}\ \min\{m, n\} \geq3(k-1),\  {\rm and}\ \max\{6, s+2-k\} \leq i \leq \frac{s+2}{2}.\]  
Analogously, the inequality 
\[H(m, n, s, k, k, i)>0\ {\rm for}\ \min\{m, n\} \geq3(k-1),\  {\rm and}\ \frac{s+2}{2} \leq i \leq \min\{k, s-4\}\]
becomes 
\[h(n, m, s, k, k, i)>0\ {\rm for}\ \min\{m, n\} \geq3(k-1),\  {\rm and}\ \max\{6, s+2-k\} \leq i \leq \frac{s+2}{2}.\]
Hence positivity for $i>\frac{s+2}{2}$ follows from positivity for $i \leq \frac{s+2}{2}$ after possibly swapping $m$ and $n$. When $i\leq \frac{s+2}{2}$, the assumptions imply $2i-2\leq s\leq i+k-2$. On the interval \([2i-2, i+k-2]\), both functions \(H(m, n, s, k, k, i)\) and \(h(m, n, s, k, k, i)\) are concave in \(s\). Hence, their minimum values over this interval must occur at the endpoints. Using the identity \(h(n,m,2i-2,k,k,i)=H(m,n,2i-2,k,k,i)\), we conclude that it suffices to verify the three inequalities: 
\begin{equation}\label{h>0,H>0}
\left \{	\begin{array}{l}
\vspace{0.1cm} h(m, n, k+i-2, k, k, i)>0, \\ 
\vspace{0.1cm} H(m, n, k+i-2, k, k, i)>0, \\ 
h(m, n, 2i-2, k, k, i)>0,
\end{array}
\right .	
\end{equation}
subject to \(\min\{m, n\} \geq 3(k-1)\) and \(\max\{6, s+2-k\} \leq i \leq \min\{\frac{s+2}{2}, k\}.\) The remaining case \(H(m,n,2i-2,k,k,i)> 0\) then follows automatically from the third inequality by symmetry.  

Firstly, we show that \[h(m, n, k+i-2, k, k, i)>0.\]

Given the assumptions \(\min\{m,n\} \geq 3(k-1)\) and \(k\geq i\geq 6\), we obtain 
\begin{equation}\label{3-1}
\begin{aligned}
\min\{m,n\}-k-i+1 \geq 3(k-1)-k-i+1 =2k-i-2>0.
\end{aligned}
\end{equation}
This implies that  
\begin{align*}
\vspace{0.1cm}&h(m, n, k+i-2, k, k, i)\\
\vspace{0.1cm}=&(n-2k+2)(k+i-2)(m-k-i+3)-(m-k-i+3)\big(i(n-2k+3)+(k-2)(k-i+1)\big)\\
\vspace{0.1cm}=&(m-k-i+3)\big((k-2)(n-3k+1)+(k-3)i\big) \\
\vspace{0.1cm}\geq &(m-k-i+3)\big((k-2)(3(k-1)-3k+1)+(k-3)i\big) \\
\vspace{0.1cm}= &(m-k-i+3)\big(2(k-4)+(k-3)(i-4)\big) \\
>&0,
\end{align*} 
where the last inequality holds under the condition \(k\geq i\geq 6\).

Secondly, we show that \[H(m, n, k+i-2, k, k, i)>0.\] 
Given that \(k\geq i\geq 6\), we obtain 
\begin{equation}\label{3-2} 
\begin{aligned}
\vspace{0.1cm}(2k-i)(i-2)-i(k-i)-i-k=k(i-5)+i>0.
\end{aligned}
\end{equation}
This further implies
\begin{align*}
\vspace{0.1cm}&H(m, n, k+i-2, k, k, i)\\
\vspace{0.1cm}=&(n-k-i+3)\big((m-k-i+1)(i-2)-k\big)-(m-k-i+2)i(k-i)\\
\vspace{0.1cm}\geq & (2k-i)\big((m-k-i+1)(i-2)-k\big)-(m-k-i+2)i(k-i)\\
\vspace{0.1cm}=& \big((2k-i)(i-2)-i(k-i)\big)(m-k-i+1)-k(2k-i)-i(k-i)\\
\vspace{0.1cm}\geq & \big((2k-i)(i-2)-i(k-i)\big)(2k-i-2)-k(2k-i)-i(k-i)\\
\vspace{0.1cm}= & (2k-i-2)\big((2k-i)(i-2)-i(k-i)-k-i\big)+(i-4)k+2(k-i)\\
>&0, 
\end{align*} 
where the first inequality follows from (\ref{3-1}) and the fact that
\begin{align*}
\vspace{0.1cm}(m-k-i+1)(i-2)-k \geq & 2(m-k-i+1)-k \geq 6(k-1)-5k +2= k-4 > 0, 
\end{align*}
 the second inequality follows from (\ref{3-1}) and (\ref{3-2}), and the last inequality follow from (\ref{3-2}).  

Finally, we show that \[h(m, n, 2i-2, k, k, i)>0.\] 
Since \(k\geq i\geq 6\) and \(n\geq 3k-3\), we have \[(i-2)(n-2k)-2\geq n-2k-2\geq k-5>0.\]
This implies that 
\begin{align*}
\vspace{0.1cm}&h(m, n, 2i-2, k, k, i)\\
\vspace{0.1cm}=&(m-2i+3)\big((i-2)(n-2k)-2\big)-i(k-i)(n-k-i+2)\\
\vspace{0.1cm}\geq & \big(3k-2i \big)\big((i-2)(n-2k)-2\big)-i(k-i)(n-k-i+2)\\
\vspace{0.1cm}= & n\big((3k-2i)(i-2)-i(k-i) \big)-\big(3k-2i \big)\big(2k(i-2)+2\big)+i(k-i)(k+i-2)\\
\vspace{0.1cm}= & n\big((2k-i)(i-3)+i\big)-\big(3k-2i \big)\big(2k(i-2)+2\big)+i(k-i)(k+i-2)\\
\vspace{0.1cm}\geq & (3k-3)\big((2k-i)(i-3)+i\big)-\big(3k-2i \big)\big(2k(i-2)+2\big)+i(k-i)(k+i-2)\\
\vspace{0.1cm}= & k^2(i-6)+(k-i)\big((i-2)^2+4\big)+i^2+4k\\
>&0.
\end{align*} 
This completes the proof.  \qed
\end{proof}

Next, we proceed to the case \(s-1 \geq i\geq s-3\) and establish the following inequality.
\begin{lemma}\label{IM2}
Let \(n, m, k, \ell, s, i\) be positive integers such that \(\min\{m,n\}\geq 3(k-1)\), \(k\geq \ell\geq s-i+2\), \(s-1 \geq i\geq s-3\) and \(3\leq i \leq k\). If \(s\leq 2i-3\), then
\begin{align*}
&(i-2)\big((m-\ell-i+2)(n-s-k+i)-(k-i+1)(\ell-s+i-1)\big)\\
&> (s-i+2)(k-i+1)(m-\ell-i+3).
\end{align*}
\end{lemma}

\begin{proof} Let
\begin{align*}
&g(m, n, k, \ell, s, i)=(s-i+2)(k-i+1)(m-\ell-i+3)\\
&\hspace{3cm}-(i-2)\big((m-\ell-i+2)(n-s-k+i)-(k-i+1)(\ell-s+i-1)\big).
\end{align*}
Given the conditions \(m \geq 3(k-1)\), \(k\geq i\) and \(k\geq \ell\), we have 
\[m-\ell-i+2\geq 3k-\ell-i-1\geq k-1>0.\] 
Note that the coefficient of \(n\) in \(g(m, n, k, \ell, s, i)\) is \(-(i-2)(m-\ell-i+2)\), which is negative. Therefore,  \(g(m, n, k, \ell, s, i)\) is a decreasing function in \(n\). Given that \(n \geq 3(k-1)\), it follows that 
\[g(m, n, k, \ell, s, i)\leq g(m, 3(k-1), k, \ell, s, i).\]
Thus, it suffices to prove that \[g(m, 3(k-1), k, \ell, s, i)<0.\]

We now consider the case \(i = s-1\), which implies \(s = i+1 \leq k+1\). Define the function
\[\phi_1(s)=s^2k + s^2 - 3sk^2 - 4sk - 7s + 15k^2 - 9k + 18.\]
Given the constraint \(k+1\geq i+1=s\geq 5\),  we compute the partial derivative with respect to \(s\): 
\begin{align*}
\frac{{\partial}\phi_1(s)}{\partial s}&=2s(k+1)-3k^2-4k-7=-2(k+1-s)(k+1)-k^2-5<0.
\end{align*}
Hence, \(\phi_1(s)\) is decreasing on this interval, so we have  
\begin{equation}\label{i-1} 
\begin{aligned}
\phi_1(s)\leq \phi_1(5)=-4(k-2)<0.
\end{aligned}
\end{equation}
Note that the coefficient of \(\ell\) in \(g(m, 3(k-1), k, \ell, s, s-1)\) is \((s-5)(3k-1-s)+3k-5\), which is positive. This result implies that
\begin{align*}
&g(m, 3(k-1), k, \ell, s, s-1)\\
&\leq g(m, 3(k-1), k, k, s, s-1)\\
&=-m(2sk-s-9k+6)+s^2k+s^2+3sk^2-13sk-4s-12k^2+36k \\
&=-m\left(\left(s-\frac{9}{2}\right)(2k-1)+\frac{3}{2}\right)+s^2k+s^2+3sk^2-13sk-4s-12k^2+36k\\
&\leq g(3(k-1), 3(k-1), k, k, s, s-1) \\
&=s^2k + s^2 - 3sk^2 - 4sk - 7s + 15k^2 - 9k + 18\\
&<0,
\end{align*}
where the last inequality follows from (\ref{i-1}). 

Next, consider the case \(i=s-2\), which implies \(s=i+2\leq k+2\) and \(s\geq 7\). Define the function
\[\phi_2(s)=s^2k + 2s^2 - 3sk^2 - 8sk - 16s + 20k^2 + 40.\]
Given the constraint \(k+2\geq s\geq 7\), we compute the partial derivative with respect to \(s\): 
\begin{align*}
\frac{{\partial}\phi_2(s)}{\partial s}&=2s(k+2)-3k^2-8k-16=-2(k+2-s)(k+2)-k^2-8<0.
\end{align*}
This shows that \( \phi_2(s)\) is decreasing on this interval, so we have 
\begin{equation}\label{i-2} 
\begin{aligned}
\phi_2(s)\leq \phi_2(7)=-k^2-7k+26<0.
\end{aligned}
\end{equation}
Note that the coefficient of \(\ell\) in \(g(m, 3(k-1), k, \ell, s, s-2)\) is \((s-6)(3k-s)+2(k-2)\), which is positive. This result implies that 
\begin{align*}
&g(m, 3(k-1), k, \ell, s, s-2)\\
&\leq g(m, 3(k-1), k, k, s, s-2)\\
&=-m(2sk - s - 12k + 8)+ s^2k  + 2s^2 + 3sk^2 -17sk -13s -16k^2 + 60k + 16\\
&=-m\left((s-6)(2k-1)+2\right)+ s^2k  + 2s^2 + 3sk^2 -17sk -13s -16k^2 + 60k + 16 \\
&\leq g(3(k-1), 3(k-1), k, k, s, s-2) \\
&=s^2k + 2s^2 - 3sk^2 - 8sk - 16s + 20k^2 + 40\\
&<0,
\end{align*}
where the last inequality follows from (\ref{i-2}).

Finally, consider the case \(i=s-3\), which implies \(s=i+3\leq k+3\) and \(s\geq 9\). Define the function 
\[\phi_3(s)=s^2k + 3s^2 - 3sk^2 - 12sk - 29s + 25k^2 +15k+ 80.\]
Given the constraint \(k+3\geq s\geq 9\), we compute the partial derivative with respect to \(s\): 
\begin{align*}
\frac{{\partial}\phi_3(s)}{\partial s}&=2s(k+3)-3k^2-12k-29=-2(k+3-s)(k+3)-k^2-11<0.
\end{align*}
This shows that \( \phi_3(s)\) is decreasing on this interval, so we have 
\begin{equation}\label{i-3} 
\begin{aligned}
\phi_3(s)\leq \phi_3(9)=-2k^2-12k+62<0.
\end{aligned}
\end{equation}
Note that the coefficient of \(\ell\) in \(g(m, 3(k-1), k, \ell, s, s-3)\) is \((s-8)(3k-s)+2(2k-5)\), which is positive. This result implies that 
\begin{align*}
&g(m, 3(k-1), k, \ell, s, s-3)\\
&\leq g(m, 3(k-1), k, k, s, s-3)\\
&=-m(2sk - s - 15k + 10) + s^2k + 3s^2 + 3sk^2 - 21sk - 26s  - 20k^2 + 90k + 50\\
&=-m\left(\left(s-\frac{15}{2}\right)(2k-1)+\frac{5}{2}\right) + s^2k + 3s^2 + 3sk^2 - 21sk - 26s  - 20k^2 + 90k + 50\\
&\leq g(3(k-1), 3(k-1), k, k, s, s-3) \\
&=s^2k + 3s^2 - 3sk^2 - 12sk - 29s + 25k^2 +15k+ 80\\
&<0,
\end{align*}
where the last inequality follows from (\ref{i-3}). This completes the proof. \qed
\end{proof}

Finally, we consider the case \(5\geq i\geq 3\) and establish the following inequality.
\begin{lemma}\label{IM3}
Let \(n, m, k, \ell, s, i\) be positive integers such that \(\min\{m,n\}\geq 3(k-1)\), \(k\geq \ell\geq s+2-i\) and \(5\geq i\geq 3\). If \(s \geq 2i-1\), then 
\begin{align*}
&(s-i)\big((m-\ell-i+2)(n-s-k+i)-(k-i+1)(\ell-s+i-1)\big)\\ 
&> i(n-s-k+i+1)(\ell-s+i-1).
\end{align*}
\end{lemma}

\begin{proof} Let
\begin{align*}
f(m, n, k, \ell, s, i)&=i(n-s-k+i+1)(\ell-s+i-1)\\
&\hspace{0.5cm}-(s-i)\big((m-\ell-i+2)(n-s-k+i)-(k-i+1)(\ell-s+i-1)\big).
\end{align*}
Given that \(\min\{m,n\} \geq 3(k-1)\) and \(k+i-2\geq s\), it follows that \(n-s-k+i\geq (3k-3)-(k+i-2)-k+i=k-1>0.\) Hence, we have 
\[f(m, n, k, \ell, s, i)\leq f(3(k-1), n, k, \ell, s, i).\]
Let \(\phi_4(s)=ns-ki-s^2+s+i^2\). We first show that \(\phi(s)>0\) for \(i\leq s\leq k+3\). Observe that the second derivative is constant and negative: 
\begin{align*}
\frac{{\partial}^2 \phi_4(s)}{\partial s^2}=-2<0, 
\end{align*}
which implies that \(\phi_4(s)\) is concave in \(s\). Now we check the endpoints of the interval. At the lower endpoint, we have \(\phi_4(i)=(n-k)i+i>0.\) At the upper endpoint, we have 
\[ \phi_4(k+3)=(k+3)(n-k-i-2)+i^2+3i\geq (k+3)(2k-i-5)+i^2+3i>0.  \]
 Since the function is concave and positive at both endpoints, it must be positive throughout the interval, i.e., \(\phi_4(s)>0\) for \(i\leq s\leq k+3\). This implies that 
\begin{align*}
\frac{{\partial} f(3(k-1), n, k, \ell, s, i)}{\partial \ell}=ns-ki-s^2+s+i^2=\phi_4(s)>0.
\end{align*}
and therefore, \( f(3(k-1), n, k, \ell, s, i)\) is increasing in \(\ell\).  Consequently, we have
\[ f(m, n, k, \ell, s, i)\leq  f(3(k-1), n, k, \ell, s, i)\leq  f(3(k-1), n, k, k, s, i).\]
It is straightforward to verify that 
\begin{align*}
\frac{{\partial}^2 f(3(k-1), n, k, k, s, i)}{\partial s^2}=2(k+i-2)>0.
\end{align*}
This implies that \(f(3(k-1), n, k, k, s, i)\) is convex in \(s\). Thus, to prove that it is negative over the entire interval, it suffices to verify the inequality at the two endpoints:
\[f(3(k-1), n, k, k, 2i-1, i)<0\ {\rm and}\ f(3(k-1), n, k, k, k+i-2, i)<0.\]

We firstly show that \[f(3(k-1), n, k, k, k+i-2, i)<0.\]

For the case \(i=3\), we have \(k\geq s+2-i\geq i+1\). Then,  
\begin{align*}
f(3(k-1), n, k, k, k+i-2, i)&=-n(2k(k-4)+5)+4k^3-19k^2+22k-3\\
&\leq -(3k-3)(2k(k-4)+5)+4k^3-19k^2+22k-3\\
&=-k(2k-7)(k-2)-3(k-4)\\
&<0.
\end{align*}

For the case \(i=4\), we have \(k\geq i+1\geq 5\). Then, 
\begin{align*}
f(3(k-1), n, k, k, k+i-2, i)&=-n\left((k-4)\left(2k-1\right)+2\right)+4k^3-21k^2+25k-2\\
&\leq-(3k-3)\left((k-4)\left(2k-1\right)+2\right)+4k^3-21k^2+25k-2\\
&=-2(k-4)((k-1)^2+1)\\
&<0.
\end{align*}

For the case \(i=5\), we have \(k\geq i+1\geq 6\). Then,
\begin{align*}
f(3(k-1), n, k, k, k+i-2, i)&=-n(2k(k-5)+7)+4k^3-23k^2+28k-1\\
&\leq-(3k-3)(2k(k-5)+7)+4k^3-23k^2+28k-1\\
&=-(2k-9)(k-2)k-5(k-4)\\
&<0.
\end{align*}

We finally show that \[f(3(k-1), n, k, k, 2i-1, i)<0.\]

For the case \(i=3\), we have \(k\geq s+2-i\geq i+1\geq 4\). Then,
\begin{align*}
f(3(k-1), n, k, k, 5, i)&=-nk - n + 3k^2 - 4k + 5\\
&\leq -(k+1)(3k-3)+ 3k^2 - 4k + 5=-4(k-2)<0.
\end{align*}

For the case \(i=4\), we have \(k\geq s+2-i\geq i+1\geq 5\). Then,
\begin{align*}
f(3(k-1), n, k, k, 7, i)&=-2nk - n + 5k^2 - 10k + 23\\
&\leq -(2k+1)(3k-3)+ 5k^2 - 10k + 23=-k^2 - 7k + 26<0.
\end{align*}

For the case \(i=5\), we have \(k\geq s+2-i\geq i+1 \geq 6\). Then, 
\begin{align*}
f(3(k-1), n, k, k, 9, i)&=-3nk - n + 7k^2 - 18k + 59\\
&\leq -(3k+1)(3k-3)+ 7k^2 - 18k + 59=-2k^2 - 12k + 62<0.
\end{align*}
This completes the proof. \qed
\end{proof}

For the special cases \((s,i)\in \{(8,5), (6,4)\}\), we verify the following inequalities.
\begin{lemma}\label{IM4}
Let \(n, m, k, \ell\) and \(i\) be positive integers such that \(\min\{m,n\}\geq 3k-3\) and \(k\geq \ell\geq i\). If \(5 \geq i \geq 4\), then 
{\small \begin{align*}
&\frac{(m-2i+3)(n-i-k+2)}{(m-\ell-i+2)(n-i-k+2)-(k-i+1)(\ell-i+1)}\\
&<\frac{1}{\binom{2i - 3}{i-1}-1}\cdot \left(\frac{n-2i+3}{k-i+1}+\frac{(i-2)(n-2i+3)}{i(n-i-k+3)}\right)+\left(1+\frac{(i-2)(n-2i+3)}{i(n-i-k+3)}\right).
\end{align*} }
\end{lemma}

\begin{proof}
 Since \(\min\{m,n\}\geq 3k-3\) and \(k\geq \ell\geq i\), we have  
\[(m-\ell-i+2)(n-i-k+2)\geq (2k-i-1)^2> (k-i+1)^2\geq (k-i+1)(\ell-i+1).\]
Since \(\frac{(m-2i+3)(n-i-k+2)}{(m-\ell-i+2)(n-i-k+2)-(k-i+1)(\ell-i+1)}-1=\frac{(n-2i+3)(\ell-i+1)}{(m-\ell-i+2)(n-i-k+2)-(k-i+1)(\ell-i+1)},\)
multiplying both sides of the required inequality by \(\frac{i(n-i-k+3)((m-\ell-i+2)(n-i-k+2)-(k-i+1)(\ell-i+1))}{n-2i+3}\) and simplifying yields directly
{
\begin{align*}
&(m-\ell-i+2)(n-i-k+2)\left(i-2+\frac{1}{\binom{2i - 3}{i-1}-1}\cdot \left(\frac{i(n-i-k+3)}{k-i+1} +(i-2)\right) \right)\\
&-(k-i+1)(\ell-i+1)\left(i-2+\frac{1}{\binom{2i - 3}{i-1}-1}\cdot \left(\frac{i(n-i-k+3)}{k-i+1} +(i-2)\right) \right)\\
&>i(n-i-k+3)(\ell-i+1).
\end{align*} }
Denote the function {\small
\begin{align*}
F(m,n,k,\ell,i)=&-i(n-i-k+3)(\ell-i+1)\\
&+(m-\ell-i+2)(n-i-k+2)\left(i-2+\frac{1}{\binom{2i - 3}{i-1}-1}\cdot \left(\frac{i(2k-i)}{k-i+1}+i-2 \right)\right)\\
&-(k-i+1)(\ell-i+1)\left(i-2+\frac{1}{\binom{2i - 3}{i-1}-1}\cdot \left(\frac{i(2k-i)}{k-i+1}+i-2 \right)\right).
\end{align*} }
Hence, it suffices to prove that \(F(m,n,k,\ell,i)>0.\)

Since \(n-i-k+2>0\) and \(m\geq 3k-3\), we have \(F(m,n,k,\ell,i)\geq F(3k-3,n,k,\ell,i).\) Furthermore, the function  \(F(3k-3,n,k,\ell,i)\) has a negative coefficient of \(\ell\), and is therefore decreasing in \(\ell\). Consequently, we obtain the following inequalities
\[F(m,n,k,\ell,i)\geq F(3k-3,n,k,\ell,i)\geq F(3k-3,n,k,k,i).\] 
The coefficient of \(n\) in \(F(3k-3,n,k,k,i)\) is given by 
{\small
\begin{align*}
&(2k-i-1)\left(i-2+\frac{1}{\binom{2i - 3}{i-1}-1}\cdot \left(\frac{i(2k-i)}{k-i+1}+i-2 \right)\right)-i(k-i+1)\\
&\geq (2k-i-1)\left(i-2\right)-i(k-i+1)\\
&= (i-4)k+2, 
\end{align*}}
which is positive. Thus, \(F(3k-3,n,k,k,i)\) is increasing in \(n\), and we conclude that
\[F(m,n,k,\ell,i)\geq F(3k-3,n,k,k,i)\geq F(3k-3,3k-3,k,k,i).\]

For the case \(i=5\), we have
{\small
\begin{align*}
&F(3k-3,3k-3,k,k,5)\\
&=\left((2k-6)^2-(k-4)^2\right)\left(3+\frac{1}{\binom{7}{4}-1}\cdot \left(\frac{5(2k-5)}{k-4}+3\right)\right)-5(2k-5)(k-4)\\
&\geq (3k^2-16k+20)\left(3+\frac{13}{34}\right)-5(2k^2-13k+20)\\
&=\frac{5}{34}\left(k^2+74k-220 \right)\\
&>0.
\end{align*}
}

For the case \(i=4\), we have
{\small
\begin{align*}
&F(3k-3,3k-3,k,k,4)\\
&=\left((2k-5)^2-(k-3)^2\right)\left(2+\frac{1}{\binom{5}{3}-1}\cdot \left(\frac{4(2k-4)}{k-3}+2\right)\right)-4(2k-4)(k-3)\\
&\geq (3k^2-14k+16)\left(2+\frac{10}{9}\right)-4(2k^2-10k+12)\\
&=\frac{4}{9}\left(3k^2-8k+4 \right)\\
&>0.
\end{align*}
}
Therefore, \(F(m,n,k,\ell,i)>0\) in both cases, which completes the proof. \qed 
\end{proof}

Following an argument analogous to that in Lemma \ref{IM4}, we obtain the following inequality.
\begin{lemma}\label{IM5}
Let \(n, m, k, \ell\) and \(i\) be positive integers such that \(\min\{m,n\}\geq 3k-3\) and \(k\geq \ell\geq i\). If \(5 \geq i \geq 4\), then 
 \begin{align*}
&\frac{(n-2i+3)(m-i-\ell+2)}{(n-k-i+2)(m-i-\ell+2)-(\ell-i+1)(k-i+1)}\\
&< \frac{1}{\binom{2i - 3}{i-1}-1}\cdot \left(\frac{m-2i+3}{\ell-i+1}+\frac{(i-2)(m-2i+3)}{i(m-i-\ell+3)}\right)+\left(1+\frac{(i-2)(m-2i+3)}{i(m-i-\ell+3)}\right).
\end{align*} 
\end{lemma}

\begin{proof}
 Since \(\min\{m,n\}\geq 3k-3\) and \(k\geq \ell\geq i\), we have 
\[(n-k-i+2)(m-i-\ell+2)\geq (2k-i-1)^2> (k-i+1)^2\geq (k-i+1)(\ell-i+1).\]
Since \(\frac{(n-2i+3)(m-i-\ell+2)}{(n-k-i+2)(m-i-\ell+2)-(\ell-i+1)(k-i+1)}-1=\frac{(m-2i+3)(k-i+1)}{(n-k-i+2)(m-i-\ell+2)-(\ell-i+1)(k-i+1)},\)
multiplying both sides of the required inequality by \(\frac{i(m-i-\ell+3)((m-\ell-i+2)(n-i-k+2)-(k-i+1)(\ell-i+1))}{m-2i+3}\) and simplifying yields directly
{
\begin{align*}
&(n-k-i+2)(m-i-\ell+2)\left(i-2+\frac{1}{\binom{2i - 3}{i-1}-1}\cdot \left(\frac{i(m-i-\ell+3)}{\ell-i+1} +i-2\right) \right)\\
&-(k-i+1)(\ell-i+1)\left(i-2+\frac{1}{\binom{2i - 3}{i-1}-1}\cdot \left(\frac{i(m-i-\ell+3)}{\ell-i+1} +i-2\right) \right)\\
&>i(m-i-\ell+3)(k-i+1).
\end{align*} }
Denote the function {
\begin{align*}
H(n,m,k,\ell,i)=&-i(m-i-\ell+3)(k-i+1)\\
&+(n-k-i+2)(m-i-\ell+2)\left(i-2+\frac{1}{\binom{2i - 3}{i-1}-1}\cdot \left(\frac{i(2k-i)}{k-i+1} +i-2\right) \right)\\
&-(k-i+1)(\ell-i+1)\left(i-2+\frac{1}{\binom{2i - 3}{i-1}-1}\cdot \left(\frac{i(2k-i)}{k-i+1} +i-2\right) \right).
\end{align*} }
Hence, it suffices to prove that \(H(n,m,k,\ell,i)>0.\)

Since \(m-i-\ell+2>0\) and \(n\geq 3k-3\), we have \(H(n,m,k,\ell,i)\geq H(3k-3,m,k,\ell,i).\) Furthermore, the coefficient of \(\ell\) in \(H(3k-3,m,k,\ell,i)\) is given by
{\small 
\begin{align*}
&i(k-i+1)-(n-2i+3)\left(i-2+\frac{1}{\binom{2i - 3}{i-1}-1}\cdot \left(\frac{i(2k-i)}{k-i+1} +i-2\right) \right)\\
&< i(k-i+1)-(3k-2i)(i-2)\\
&= -(i-3)(2k-i), 
\end{align*}}
which is negative. Therefore, we have 
\[H(n, m, k, \ell, i)\geq H(3k-3,m,k,\ell,i)\geq H(3k-3,m,k,k,i).\] 
The coefficient of \(m\) in \(H(3k-3,m,k,k,i)\) is given by 
{\small
\begin{align*}
&(2k-i-1)\left(i-2+\frac{1}{\binom{2i - 3}{i-1}-1}\cdot \left(\frac{i(2k-i)}{k-i+1} +i-2\right) \right)-i(k-i+1)\\
&\geq (2k-i-1)\left(i-2\right)-i(k-i+1)\\
&= (i-4)k+2, 
\end{align*}}
which is positive. Therefore, we have 
\[H(n, m, k, \ell, i) \geq H(3k-3,m,k,k,i) \geq H(3k-3,3k-3,k,k,i).\]
It is easy to check that 
\[H(3k-3,3k-3,k,k,i)=F(3k-3,3k-3,k,k,i),\]
where \(F(m,n,k,\ell,i)\) is defined in Lemma \ref{IM4}. Hence, we have \(H(n, m, k,\ell, i)\geq H(3k-3,3k-3,k,k,i)>0.\) This completes the proof. \qed
\end{proof}

\section{Proof of Theorem \ref{TM}}

In this section, we prove Theorem \ref{TM}.  We begin by introducing the concept of up-shadow, which will be used in the proof. 

For a $j$-uniform family \(\mathcal{F}\subseteq \binom{[n]}{j}\), its {\em up-shadow} is defined as 
\[ \nabla(\mathcal{F})=\left\{B\in\binom{[n]}{j+1}:A\subset B\text{ for some }A\in\mathcal{F}\right\}.\]
Estimating the minimum possible size of \(\nabla(\mathcal{F})\) for a family \(\mathcal{F}\) of a given size is an important tool in extremal set theory. Indeed, Sperner's foundational work on the subject relies heavily on such a bound.

\begin{lemma}[Sperner \cite{S1928}]\label{NMP} 
Let $n$ and $j$ be two positive integers with $1\leq j\leq n - 1$. For any non-empty $\mathcal{F}\subseteq\binom{[n]}{j}$, it holds that 
\[
\frac{|\nabla(\mathcal{F})|}{|\mathcal{F}|}\geq\frac{\binom{n}{j + 1}}{\binom{n}{j}}.
\]
\end{lemma}

For the case where \( g_{i}^{*}(\mathcal{F}) \neq \emptyset \) and \(g_j(\mathcal{F}) \neq \emptyset \)  for some  \(j<i\), we give the following lower bound estimate for  \(|\mathcal{F}|\).

\begin{lemma}\label{NMP1} 
Let \(n\) and \(k\) be positive integers with \(n\geq 3k-3\), and let \(\mathcal{F}\) be a left-compressed subfamily of \(\binom{[n]}{k}\). Fix \(g(\mathcal{F})\in G_{*}(\mathcal{F})\) satisfying the compression property in Lemma~{\rm \ref{lemkl}(i)}, and define \(s=s^{+}(g(\mathcal{F}))\). Let \(i\) be an integer with \(3\leq i\leq k\) such that \(g_i^{*}(\mathcal{F})\neq\emptyset\). If \(g_j(\mathcal{F})\neq\emptyset\) for some \(j<i\), then 
\[
|\mathcal{F}|\geq |g^{*}_i(\mathcal{F})|\left(\binom{n-s}{k-i}+\frac{s-i}{i}\binom{n-s+1}{k-i}\right)+\frac{s-i}{i}\binom{n-s+1}{k-i}+\binom{n-s+1}{k-i+1}.
\]
\end{lemma}

\begin{proof}
Let \(j\) be the minimum size of a member of \(g(\mathcal F)\), so \(j<i\). By the compression property in Lemma \ref{lemkl}(i) and the minimality of \(j\), we have \([j]\in g_j(\mathcal F)\). Since \([j]\subsetneq [i-1]\cup\{s\}\) and \(g(\mathcal F)\) is an antichain, it follows that \([i-1]\cup\{s\}\notin g_i^*(\mathcal F)\). 
Define 
\begin{equation}\label{nag}
\nabla(g_{i}^{*}(\mathcal{F})')=\left\{F \in\binom{[s - 1]}{i}: E \subset F\text{ for some }E \in g_{i}^{*}(\mathcal{F})' \right\}
\end{equation}
and 
\[{\cal H}=\{[i-1]\cup \{a\}:~ i\leq a\leq s-1\}.\]
It is straightforward to verify that 
\begin{equation}\label{as}
|{\cal H}\cap \{S_{as}(D):~ 1\leq a\leq s-1\}|\leq 1\ {\rm for\ each}\ D\in g_{i}^{*}(\mathcal{F}).
\end{equation}

We first prove that
\begin{equation}\label{gi}
|\nabla(g_{i}^{*}(\mathcal{F})')\setminus {\cal H}|\geq \frac{(s-i)}{i}|g_{i}^{*}(\mathcal{F})|-\frac{(i-1)(s-i)}{i}.
\end{equation}
Denote 
\[{\cal G}=\left\{(E, F):~ E \subseteq F, F\in \nabla(g_{i}^{*}(\mathcal{F})')\setminus {\cal H}, E\in g_{i}^{*}(\mathcal{F})' \right\}\]
and
\[{\cal H}_1=\{([i-1]\cup \{a\})\setminus \{b\}:~ i\leq a\leq s-1, 1\leq b\leq i-1\}.\]
For each \(F\in \nabla(g_{i}^{*}(\mathcal{F})')\setminus {\cal H}\), there are at most \(i\) sets \(E\in g_{i}^{*}(\mathcal{F})'\) such that \(E\subseteq F\). Thus we have 
\[i|\nabla(g_{i}^{*}(\mathcal{F})')\setminus {\cal H}|\geq |{\cal G}|.\]
For each \(E\in {\cal H}_1\cap g_{i}^{*}(\mathcal{F})'\), inequality (\ref{as}) implies that there exist \(s-i-1\) sets \(F\in \nabla(g_{i}^{*}(\mathcal{F})')\setminus {\cal H}\) such that \(E\subseteq F\). For each \(E\in g_{i}^{*}(\mathcal{F})'\setminus {\cal H}_1\), there exist \(s-i\) such sets \(F\). Consequently, 
\[|{\cal G}|\geq (s-i-1) |{\cal H}_1\cap g_{i}^{*}(\mathcal{F})'|+(s-i)|g_{i}^{*}(\mathcal{F})'\setminus {\cal H}_1|.\]
Given that \(|{\cal H}_1|\leq (i-1)(s-i)\), we conclude that 
\[
\begin{array}{l}
\vspace{0.2cm}i|\nabla(g_{i}^{*}(\mathcal{F})')\setminus {\cal H}|\geq \left \{	
\begin{array}{ll}
\vspace{0.2cm} (s-i-1) |g_{i}^{*}(\mathcal{F})|,\ \ \ \ \ \ \ \ \ \ \ \ \ \ \ \ {\rm if}\ |g_{i}^{*}(\mathcal{F})|\leq (i-1)(s-i),\\ 
 |g_{i}^{*}(\mathcal{F})|(s-i)-(i-1)(s-i),\ {\rm if}\ |g_{i}^{*}(\mathcal{F})|\geq (i-1)(s-i),
	\end{array}
\right.
\end{array}
\]
and in either case the value of the right-hand side is at least 
\[ (s-i)|g_{i}^{*}(\mathcal{F})|-(i-1)(s-i). \]
Therefore, inequality (\ref{gi}) holds.

Finally, we establish the lower bound for \(|\mathcal{F}|\):
\[
|\mathcal{F}|\geq |g^{*}_i(\mathcal{F})|\left(\binom{n-s}{k-i}+\frac{s-i}{i}\binom{n-s+1}{k-i}\right)+\frac{s-i}{i}\binom{n-s+1}{k-i}+\binom{n-s+1}{k-i+1}.
\] 
Note that 
\[\binom{n-i+1}{k-i+1}-\binom{n-s+1}{k-i+1}=\sum\limits_{c=0}^{s-i-1}\binom{n-s+1+c}{k-i}\geq (s-i)\binom{n-s+1}{k-i}.\]
Then we have  
\begin{equation}\label{si1}
\begin{aligned}
&\binom{n-i+1}{k-i+1}-\frac{(i-1)(s-i)}{i}\binom{n-s+1}{k-i}\\
\geq &(s-i)\binom{n-s+1}{k-i}+\binom{n-s+1}{k-i+1}-\frac{(i-1)(s-i)}{i}\binom{n-s+1}{k-i}\\
=&\binom{n-s+1}{k-i+1}+\frac{s-i}{i}\binom{n-s+1}{k-i}.
\end{aligned}
\end{equation}
Since \(j\leq i-1\), we have 
\begin{align*}
\vspace{0.2cm}|\mathcal{F}| &\geq \left|\mathcal{D}(g_{i}^{*}(\mathcal{F})\cup \nabla(g_{i}^{*}(\mathcal{F})') \cup \{[j]\})\right|\\
\vspace{0.2cm}& = \left|\mathcal{D}(g_{i}^{*}(\mathcal{F})) \right|+\left| \mathcal{D}(\nabla(g_{i}^{*}(\mathcal{F})'))\cup\mathcal{D}([j]) \right|\\
\vspace{0.2cm}& \geq \left|\mathcal{D}(g_{i}^{*}(\mathcal{F})) \right|+\left| \mathcal{D}(\nabla(g_{i}^{*}(\mathcal{F})'))\cup\mathcal{D}([i-1]) \right|\\
\vspace{0.2cm}& = \left|\mathcal{D}(g_{i}^{*}(\mathcal{F})) \right|+\left| \mathcal{D}(\nabla(g_{i}^{*}(\mathcal{F})')\setminus {\cal H} )\right| + \left|\mathcal{D}([i-1]) \right|\\
\vspace{0.2cm}& \geq |g_{i}^{*}(\mathcal{F})|\binom{n - s}{k - i}+|\nabla(g_{i}^{*}(\mathcal{F})')\setminus {\cal H}|\binom{n - s + 1}{k - i}+\binom{n-i+1}{k-i+1}.
\end{align*}
Substituting the estimate for \(|\nabla(g_{i}^{*}(\mathcal{F})')\setminus {\cal H}|\) from (\ref{gi}) and applying inequality (\ref{si1}), we obtain the following lower bound:
\[ |g^{*}_i(\mathcal{F})|\left(\binom{n-s}{k-i}
+\frac{s-i}{i}\binom{n-s+1}{k-i}\right)+\frac{s-i}{i}\binom{n-s+1}{k-i}+\binom{n-s+1}{k-i+1}.\]
This completes the proof. \qed
\end{proof}

We now start to prove the main theorem.

\noindent \textbf{Proof of Theorem \ref{TM}}. By Fact \ref{lcl} and Lemma \ref{stl}, we may assume that \(\mathcal{A}\subseteq\binom{[n]}{k}\) and \(\mathcal{B}\subseteq\binom{[m]}{\ell}\) are two left-compressed cross-\(2\)-intersecting families, and we may also assume that the product \(|\mathcal{A}||\mathcal{B}|\) is maximum. Let \(g(\mathcal{A})\in G_{*}(\mathcal{A})\) and \(g(\mathcal{B})\in G_{*}(\mathcal{B})\) be the generating sets defined in Lemma~\ref{lemkl}, so that \(s:=\max\{s^{+}(g(\mathcal{A})),s^{+}(g(\mathcal{B}))\}\) is minimal. By Theorem \ref{AK97}, we have
\[
|\mathcal{A}||\mathcal{B}| \geq \binom{n - 2}{k - 2}\binom{m - 2}{\ell - 2} \geq |\mathcal{F}(n, k, 2, 1)||\mathcal{F}(m, \ell, 2, 1)|.
\]
To complete the proof, we now show that
\[
|\mathcal{A}||\mathcal{B}| \leq \binom{n - 2}{k - 2}\binom{m - 2}{\ell - 2}.
\]

If \( s = 2 \), the cross-\(2\)-intersection property of \( g(\mathcal{A}) \) and \( g(\mathcal{B}) \) implies \( g(\mathcal{A}) = g(\mathcal{B}) = \{[2]\} \). Hence
\[
\mathcal{A} = \left\{ A \in \binom{[n]}{k} : [2] \subset A \right\}, \mathcal{B} = \left\{ B \in \binom{[m]}{\ell} : [2] \subset B \right\} \text{ and } |\mathcal{A}||\mathcal{B}| = \binom{n - 2}{k - 2}\binom{m - 2}{\ell - 2}.
\]
Therefore, for the remainder of the proof, we assume \( s \geq 3 \). Let \( i\ (2\leq i\leq s) \) be the smallest integer such that \( g_{i}^{*}(\mathcal{A}) \neq \emptyset \). Then, by (ii) of Lemma \ref{lemkl}, we have \( g_{s+2-i}^{*}(\mathcal{B}) \neq \emptyset \). 

We divide the proof into four cases based on the relationship between \(i\) and \(s\). 

{\bf Case 1}: \( i = 2 \). Then \( [s] \in g_{s+2-i}^{*}(\mathcal{B}) = g_{s}^{*}(\mathcal{B}) \). Since the elements of \( g(\mathcal{B}) \) are minimal with respect to set inclusion, we have \( g(\mathcal{B}) = \{[s]\} \). By the maximality of \( |\mathcal{A}||\mathcal{B}| \), we have  \( g(\mathcal{A}) = \binom{[s]}{2} \). Thus, 
\[
|\mathcal{A}| = \sum_{2 \leq w \leq s} \binom{s}{w} \binom{n - s}{k - w} \text{ and } |\mathcal{B}| = \binom{m - s}{\ell - s}.
\]
Now, define the families
\[\mathcal{A}_1 = \left\{A \in \binom{[n]}{k} : |A \cap [s-1]| \geq 2\right\},\ \ \mathcal{B}_1 = \left\{B \in \binom{[m]}{\ell} : [s-1] \subset B\right\}.\]
Clearly, \(\mathcal{A}_1\) and \(\mathcal{B}_1\) are cross-\(2\)-intersecting with
\[
|\mathcal{A}_1| = \sum_{2 \leq w \leq s-1} \binom{s-1}{w} \binom{n-s+1}{k-w} \text{ and } |\mathcal{B}_1| = \binom{m-s+1}{\ell-s+1}.
\]
Then, we have
{\small \begin{align*}
&|\mathcal{A}| - |\mathcal{A}_1| 
=\sum\limits_{2 \leq w \leq s} \binom{s}{w} \binom{n - s}{k - w}-\sum\limits_{2 \leq w \leq s-1} \binom{s-1}{w} \binom{n-s+1}{k-w}
=(s-1)\binom{n-s}{k-2}
\end{align*}}
and \(|\mathcal{B}_1| - |\mathcal{B}| = \binom{m-s}{\ell-s+1}\). From the assumptions \(m \geq 3(k-1)\) and \(k\geq \ell\), it follows that 
\begin{align*}
s(m - \ell) - 2(m - s + 1) &= (s - 2)m - s(\ell - 2) - 2 \\
&\geq 3(s - 2)(k-1) - s(\ell - 2) - 2 \\
& = 2(s - 3)(k - 1)+s(k-\ell)+s-2 \\
& > 0.
\end{align*}
Therefore,
\begin{align*}
|\mathcal{A}_1||\mathcal{B}_1| - |\mathcal{A}||\mathcal{B}| &=\left(|\mathcal{A}|-(s-1) \binom{n-s}{k-2} \right)|\mathcal{B}_1|-|\mathcal{A}|\left(|\mathcal{B}_1|-\binom{m-s}{\ell-s+1}\right)\\
&=\binom{m-s}{\ell-s+1}\left(\sum_{2 \leq w \leq s}\binom{s}{w} \binom{n - s}{k - w}\right)-(s-1)\binom{n - s}{k - 2}\binom{m - s+1}{\ell - s+1}\\
&>\binom{n - s}{k - 2}\left(\binom{s}{2} \binom{m-s}{\ell-s+1} -(s-1)\binom{m-s+1}{\ell-s+1} \right)\\
&=(s-1)\binom{n - s}{k - 2}\binom{m-s}{\ell-s+1}  \left(\frac{s(m-\ell)-2(m-s+1)}{2(m-\ell)}\right)\\
&> 0. 
\end{align*}
This yields the inequality \(|\mathcal{A}_1||\mathcal{B}_1|> |\mathcal{A}||\mathcal{B}|\), which contradicts the maximality of \(|\mathcal{A}||\mathcal{B}|\). 

{\bf Case 2}: \(i=s\). Since \( [s]\in g(\mathcal{A}) \) and \( g(\mathcal{A}) \) is an antichain, we have \( g(\mathcal{A}) = \{[s]\} \). By the maximality of \( |\mathcal{A}||\mathcal{B}| \), we have  \( g(\mathcal{B}) = \binom{[s]}{2} \). Consequently,  
\[
|\mathcal{A}| = \binom{n - s}{k - s} \text{ and } |\mathcal{B}| = \sum_{2 \leq w \leq s} \binom{s}{w} \binom{m - s}{\ell - w}.
\]
Now, define the families
\[\mathcal{A}_2 =\left\{A \in \binom{[n]}{k} : [s-1] \subset A\right\},\ \mathcal{B}_2 = \left\{B \in \binom{[m]}{\ell} : |B \cap [s-1]| \geq 2 \right\}.\]
Clearly, \(\mathcal{A}_2\) and \(\mathcal{B}_2\) are cross-\(2\)-intersecting with
\[
|\mathcal{A}_2| = \binom{n-s+1}{k-s+1} \text{ and } |\mathcal{B}_2| = \sum_{2 \leq w \leq s-1} \binom{s-1}{w} \binom{m-s+1}{\ell-w} .
\]
Following an argument analogous to that in Case 1, we obtain 
\begin{align*}
|\mathcal{A}_2||\mathcal{B}_2| - |\mathcal{A}||\mathcal{B}| &=\left(|\mathcal{B}|-(s-1) \binom{m-s}{\ell-2} \right)|\mathcal{A}_2|-|\mathcal{B}|\left(|\mathcal{A}_2|-\binom{n-s}{k-s+1}\right)\\
&\geq \binom{m - s}{\ell - 2}\left(\binom{s}{2} \binom{n-s}{k-s+1} -(s-1)\binom{n-s+1}{k-s+1} \right)\\
&=(s-1)\binom{m - s}{\ell - 2}\binom{n-s}{k-s+1}  \left(\frac{s(n-k)-2(n-s+1)}{2(n-k)}\right)\\
&=(s-1)\binom{m - s}{\ell - 2}\binom{n-s}{k-s+1}  \left(\frac{(s-2)n-sk+2s-2}{2(n-k)}\right)\\
&\geq(s-1)\binom{m - s}{\ell - 2}\binom{n-s}{k-s+1}  \left(\frac{(s-2)(3k-3)-sk+2s-2}{2(n-k)}\right)\\
&=(s-1)\binom{m - s}{\ell - 2}\binom{n-s}{k-s+1}  \left(\frac{(s-3)(2k-1)+1}{2(n-k)}\right)> 0, 
\end{align*}
which contradicts the maximality of \(|\mathcal{A}||\mathcal{B}|\). Therefore, for the remainder of the proof, we assume \( s-1\geq i \geq 3 \).


The case \(s=3\) is covered by Cases $1$ and $2$. Therefore, we now consider $s\geq 4.$

{\bf Case 3}: \( s = 4 \). In this case, we have \( i =3 \), which implies \( g_{3}^{*}(\mathcal{A}) \neq \emptyset \) and \( g_{3}^{*}(\mathcal{B}) \neq \emptyset \). If \([2] \in g(\mathcal{A}) \cap g(\mathcal{B})\), then \( g(\mathcal{A}) = g(\mathcal{B}) = \{[2]\}\), which implies \( s = s^{+}(g(\mathcal{A})) = s^{+}(g(\mathcal{B})) = 2 \), yielding a contradiction. Therefore, \([2] \not\in g(\mathcal{A})\) or \([2] \not\in g(\mathcal{B})\).  We proceed by considering three subcases according to the membership of \([2]\) in \(g(\mathcal{A})\) and \(g(\mathcal{B})\). 

{\bf Subcase 1}:\ \([2] \not\in g(\mathcal{A})\) and \([2]\in g(\mathcal{B})\).  By the maximality of $|\mathcal{A}||\mathcal{B}|$, we have
\[
g(\mathcal{B}) = \{\{1,2\}, \{1,3,4\}, \{2,3,4\}\} \text{ and } g(\mathcal{A}) = \{\{1,2,3\}, \{1,2,4\} \}.
\]
Consequently, 
\[
\mathcal{B} = \left\{B \in \binom{[m]}{\ell} : [2] \subset B \text{ or } |B \cap [4]| \geq 3\right\} \text{ and}
\]
\[
\mathcal{A} = \left\{A \in \binom{[n]}{k} : [2] \subset A \text{ and } |A \cap [4]| \geq 3\right\}.
\]
It follows that 
\[|\mathcal{A}||\mathcal{B}| = \left( \binom{n-2}{k-2} - \binom{n-4}{k-2} \right)\left( \binom{m-2}{\ell-2} + 2 \binom{m-4}{\ell-3} \right) .\]
Now consider the expression 
\begin{align*}
\vspace{0.1cm}&2\binom{m-4}{\ell-3}\binom{n-2}{k-2}-\binom{m-2}{\ell-2}\binom{n-4}{k-2}-2\binom{m-4}{\ell-3}\binom{n-4}{k-2}\\
\vspace{0.1cm}&=2\binom{m-4}{\ell-3}\binom{n-2}{k-2}
\left(1-\frac{(m-2)(m-3)(n-k)(n-k-1)}{2(\ell-2)(m-\ell)(n-2)(n-3)}-\frac{(n-k)(n-k-1)}{(n-2)(n-3)} \right)\\
\vspace{0.1cm}&\leq 2\binom{m-4}{\ell-3}\binom{n-2}{k-2}
\left(1-\frac{(m-2)(m-3)(2k-3)}{3(\ell-2)(m-\ell)(3k-5)}-\frac{4k-6}{9k-15} \right)\\
\vspace{0.1cm}&\leq 2\binom{m-4}{\ell-3}\binom{n-2}{k-2}
\left(1-\frac{2(m-2)(m-3)}{9(\ell-2)(m-\ell)}-\frac{4}{9} \right)\\
\vspace{0.1cm}&= 2\binom{m-4}{\ell-3}\binom{n-2}{k-2}
\left(\frac{5(\ell-2)(m-\ell)-2(m-2)(m-3)}{9(\ell-2)(m-\ell)} \right)\\
\vspace{0.1cm}&\leq 2\binom{m-4}{\ell-3}\binom{n-2}{k-2}
\left(\frac{5(k-2)(m-3)-2(3k-5)(m-3)}{9(\ell-2)(m-\ell)} \right)\\
\vspace{0.1cm}&= -\frac{2k(m-3)}{9(\ell-2)(m-\ell)}\binom{m-4}{\ell-3}\binom{n-2}{k-2}\\
\vspace{0.1cm}&<0,
\end{align*}
where the first inequality is derived from 
\[ \frac{n-k}{n-2}\geq \frac{3(k-1)-k}{3k-5}=\frac{2k-3}{3k-5}, \ \  \frac{n-k-1}{n-3}\geq  \frac{3(k-1)-k-1}{3(k-1)-3}=\frac{2}{3}, \]
the second inequality follows from the relation \(\frac{2k-3}{3k-5}> \frac{2}{3}\) and the third inequality follows from the assumptions \(k\geq \ell\geq s+2-i\geq 3\) and \(m\geq 3k-3\). The above inequality implies that
\begin{align*}
2\binom{m-4}{\ell-3}\binom{n-2}{k-2}<\binom{m-2}{\ell-2}\binom{n-4}{k-2}+2\binom{m-4}{\ell-3}\binom{n-4}{k-2}. 
\end{align*}
Therefore, we conclude that
\begin{align*}
|\mathcal{A}||\mathcal{B}| = \left( \binom{n-2}{k-2} - \binom{n-4}{k-2} \right)\left( \binom{m-2}{\ell-2} + 2 \binom{m-4}{\ell-3} \right)< \binom{n-2}{k-2}\binom{m-2}{\ell-2},
\end{align*}
which leads to a contradiction.

{\bf Subcase 2}:\ \([2] \in g(\mathcal{A})\) and \([2] \not\in g(\mathcal{B})\). By the maximality of $|\mathcal{A}||\mathcal{B}|$, we have
\[
g(\mathcal{A}) = \{\{1,2\}, \{1,3,4\}, \{2,3,4\}\} \text{ and } g(\mathcal{B}) = \{\{1,2,3\}, \{1,2,4\}\}.
\]
It follows that 
\begin{align*}
|\mathcal{A}||\mathcal{B}| = \left( \binom{n-2}{k-2}+2\binom{n-4}{k-3} \right)\left( \binom{m-2}{\ell-2}- \binom{m-4}{\ell-2} \right).
\end{align*}
Following an argument analogous to that in Subcase 1, we obtain
\begin{align*}
\vspace{0.1cm}&2\binom{n-4}{k-3}\binom{m-2}{\ell-2}-\binom{n-2}{k-2}\binom{m-4}{\ell-2}-2\binom{n-4}{k-3}\binom{m-4}{\ell-2}\\
\vspace{0.1cm}&=2\binom{n-4}{k-3}\binom{m-2}{\ell-2}
\left(1-\frac{(n-2)(n-3)(m-\ell)(m-\ell-1)}{2(k-2)(n-k)(m-2)(m-3)}-\frac{(m-\ell)(m-\ell-1)}{(m-2)(m-3)} \right)\\
\vspace{0.1cm}&\leq 2\binom{n-4}{k-3}\binom{m-2}{\ell-2}
\left(1-\frac{(n-2)(n-3)(2\ell-3)}{3(k-2)(n-k)(3\ell-5)}-\frac{4\ell-6}{9\ell-15} \right)\\
\vspace{0.1cm}&\leq 2\binom{n-4}{k-3}\binom{m-2}{\ell-2}
\left(1-\frac{2(n-2)(n-3)}{9(k-2)(n-k)}-\frac{4}{9} \right)\\
\vspace{0.1cm}&= 2\binom{n-4}{k-3}\binom{m-2}{\ell-2}
\left(\frac{5(k-2)(n-k)-2(n-2)(n-3)}{9(k-2)(n-k)} \right)\\
\vspace{0.1cm}&\leq 2\binom{n-4}{k-3}\binom{m-2}{\ell-2}
\left(\frac{5(k-2)-2(n-2)}{9(k-2)} \right)\\
\vspace{0.1cm}&\leq 2\binom{n-4}{k-3}\binom{m-2}{\ell-2}
\left(\frac{5(k-2)-2(3k-5)}{9(k-2)} \right)\\
\vspace{0.1cm}&= \frac{-2 k}{9(k-2)}\binom{n-4}{k-3}\binom{m-2}{\ell-2}\\
&<0.
\end{align*}
This implies that
\begin{align*}
2\binom{n-4}{k-3}\binom{m-2}{\ell-2}< \binom{n-2}{k-2}\binom{m-4}{\ell-2}+2\binom{n-4}{k-3}\binom{m-4}{\ell-2}.
\end{align*}
Therefore, we conclude that 
\begin{align*}
|\mathcal{A}||\mathcal{B}| = \left( \binom{n-2}{k-2}+2 \binom{n-4}{k-3} \right)\left( \binom{m-2}{\ell-2}- \binom{m-4}{\ell-2} \right)< \binom{n-2}{k-2}\binom{m-2}{\ell-2}, 
\end{align*}
which leads to a contradiction.

{\bf Subcase 3}:\ \([2] \not\in g(\mathcal{A})\) and \([2] \not\in g(\mathcal{B})\).  By (i) of Lemma \ref{lemkl}, we have \(|F| \geq 3\) for all \(F \in g(\mathcal{A}) \cup g(\mathcal{B})\). It follows from the maximality of $|\mathcal{A}||\mathcal{B}|$ that 
\[
g(\mathcal{A}) = \binom{[4]}{3}\ \text{and}\ g(\mathcal{B}) = \binom{[4]}{3}.
\]
Consequently, 
\[
\mathcal{A} = \mathcal{F}(n, k, 2, 1) = \left\{A \in \binom{[n]}{k} : |A \cap [4]| \geq 3\right\} \text{ and} 
\] 
\[
\mathcal{B} = \mathcal{F}(m, \ell, 2, 1) = \left\{B \in \binom{[m]}{\ell} : |B \cap [4]| \geq 3\right\}.
\]  
If \(\max\{m, n\} > 3(k-1)\), then by Theorem \ref{AK97}, we have 
\[\binom{n - 2}{k - 2}\binom{m - 2}{\ell - 2}> |\mathcal{F}(n, k, 2, 1)||\mathcal{F}(m, \ell, 2, 1)|,\]
which leads to a contradiction. Therefore, the maximality of \(|\mathcal{A}||\mathcal{B}|\) implies that \(m=n = 3k-3\) and \( k=\ell\).

{\bf Case 4}: \( s \geq 5\ (s-1\geq i\geq 3) \). Then, by (ii) of Lemma \ref{lemkl}, we have \( g_{s+2-i}^{*}(\mathcal{B}) \neq \emptyset \). Define \[\mathcal{A}_1 = \mathcal{A} \cup \mathcal{D}(g_{i}^{*}(\mathcal{A})'),\ \ \mathcal{B}_1 = \mathcal{B} \setminus \mathcal{D}(g_{s+2-i}^{*}(\mathcal{B})).\] 
By (iii) of Lemma \ref{lemkl}, the families \(\mathcal{A}_1\) and \(\mathcal{B}_1\) are cross-\(2\)-intersecting, and
\[
|\mathcal{A}_1||\mathcal{B}_1| = \left( |\mathcal{A}| + |g_{i}^{*}(\mathcal{A})| \binom{n-s}{k-i+1} \right) \left( |\mathcal{B}| - |g_{s+2-i}^{*}(\mathcal{B})| \binom{m-s}{\ell-s-2+i} \right) \leq |\mathcal{A}||\mathcal{B}|,
\]
where the inequality follows from the maximality of \(|\mathcal{A}||\mathcal{B}|\). This implies that 
\begin{equation}\label{gs11}
\frac{|\mathcal{B}|}{|\mathcal{A}| + |g_{i}^{*}(\mathcal{A})| \binom{n-s}{k-i+1}}  \leq \frac{|g_{s+2-i}^{*}(\mathcal{B})| \binom{m-s}{\ell-s-2+i}}{|g_{i}^{*}(\mathcal{A})| \binom{n-s}{k-i+1}}
\end{equation}
and
\begin{equation}\label{gs12}
\frac{|\mathcal{B}|}{|g_{s+2-i}^{*}(\mathcal{B})|} \binom{n-s}{k-i+1} \leq \frac{|\mathcal{A}| }{|g_{i}^{*}(\mathcal{A})|}\binom{m-s}{\ell-s-2+i}+\binom{n-s}{k-i+1}\binom{m-s}{\ell-s-2+i}.
\end{equation}
Now, define \[\mathcal{A}_2 = \mathcal{A} \setminus \mathcal{D}(g_{i}^{*}(\mathcal{A})),\ \ \mathcal{B}_2 = \mathcal{B} \cup \mathcal{D}(g_{s+2-i}^{*}(\mathcal{B})').\] 
Similarly, \(\mathcal{A}_2\) and \(\mathcal{B}_2\) are also cross-\(2\)-intersecting families with
\[
|\mathcal{A}_2||\mathcal{B}_2| = \left( |\mathcal{A}| - |g_{i}^{*}(\mathcal{A})| \binom{n-s}{k-i} \right) \left( |\mathcal{B}| + |g_{s+2-i}^{*}(\mathcal{B})| \binom{m-s}{\ell-s+i-1} \right) \leq |\mathcal{A}||\mathcal{B}|. 
\]
Consequently, we obtain
\begin{equation}\label{gs21}
\frac{|\mathcal{A}|}{|\mathcal{B}| + |g_{s+2-i}^{*}(\mathcal{B})| \binom{m-s}{\ell-s+i-1}}  \leq \frac{|g_{i}^{*}(\mathcal{A})| \binom{n-s}{k-i}}{|g_{s+2-i}^{*}(\mathcal{B})| \binom{m-s}{\ell-s+i-1}}
\end{equation}
and
\begin{equation}\label{gs22}
\frac{|\mathcal{A}| }{|g_{i}^{*}(\mathcal{A})|}\binom{m-s}{\ell-s+i-1}\leq \frac{|\mathcal{B}|}{|g_{s+2-i}^{*}(\mathcal{B})|} \binom{n-s}{k-i} +\binom{n-s}{k-i}\binom{m-s}{\ell-s+i-1}.
\end{equation}
Combining  (\ref{gs11}) and (\ref{gs21}), we have
\begin{equation}\label{gs3}
\frac{|\mathcal{A}|}{|\mathcal{A}| + |g_{i}^{*}(\mathcal{A})| \binom{n-s}{k-i+1}} \cdot \frac{|\mathcal{B}|}{|\mathcal{B}| + |g_{s+2-i}^{*}(\mathcal{B})| \binom{m-s}{\ell-s+i-1}}  \leq \frac{\binom{m-s}{\ell-s+i-2} \binom{n-s}{k-i}}{\binom{n-s}{k-i+1} \binom{m-s}{\ell-s+i-1}}.
\end{equation}

Since \(\mathcal{A}\) is left-compressed, we have \( \mathcal{D}(\nabla(g_{i}^{*}(\mathcal{A})')) \subseteq \mathcal{A}\), where \(\nabla(g_{i}^{*}(\mathcal{A})')\) is as defined in (\ref{nag}).
By Lemma \ref{NMP}, we have 
\[\frac{|\nabla(g_{i}^{*}(\mathcal{\mathcal{A}})')|}{|g_{i}^{*}(\mathcal{A})|}=\frac{|\nabla(g_{i}^{*}(\mathcal{A})')|}{|g_{i}^{*}(\mathcal{A})'|} \geq \frac{\binom{s - 1}{i}}{\binom{s - 1}{i - 1}}.\]
Therefore, we obtain
\begin{equation}\label{gs6}
|\mathcal{A}| \geq |\mathcal{D}(\nabla(g_{i}^{*}(\mathcal{A})') \cup g_{i}^{*}(\mathcal{A}))| \geq \frac{|g_{i}^{*}(\mathcal{A})|}{\binom{s - 1}{i - 1}}\left(\binom{s - 1}{i - 1}\binom{n - s}{k - i}+\binom{s - 1}{i}\binom{n - s + 1}{k - i}\right).
\end{equation}
Consequently, 
\begin{equation}\label{gs7}
\frac{|\mathcal{A}|}{|\mathcal{A}| + |g_{i}^{*}(\mathcal{A})| \binom{n-s}{k-i+1}}\geq
\frac{\binom{s - 1}{i - 1}\binom{n - s}{k - i}+\binom{s - 1}{i}\binom{n - s + 1}{k - i}}{\binom{s - 1}{i - 1}\binom{n - s+1}{k - i+1}+\binom{s - 1}{i}\binom{n - s + 1}{k - i}}=\frac{(k-i+1)S(n,s,i,k)}{(n-s+1)T(n,s,i,k)}.
\end{equation}
where $S(n,s,i,k)$ and $T(n,s,i,k)$ are defined as in Section 3. Similarly, we have
\begin{equation}\label{gs8} 
|\mathcal{B}| \geq \frac{|g_{s+2-i}^{*}(\mathcal{B})|}{\binom{s - 1}{s+1-i}}\left(\binom{s - 1}{s+1-i}\binom{m - s}{\ell-s +i-2}+\binom{s - 1}{s+2-i}\binom{m - s + 1}{\ell- s+i-2}\right)
\end{equation}
and then it holds that
\begin{equation}\label{gs9} 
\begin{aligned}
\vspace{2cm}\frac{|\mathcal{B}|}{|\mathcal{B}| + |g_{s+2-i}^{*}(\mathcal{B})| \binom{m-s}{\ell-s+i-1}}  & \geq \frac{\binom{s - 1}{s+1-i}\binom{m - s}{\ell-s+i-2}+\binom{s - 1}{s+2-i}\binom{m - s + 1}{\ell- s +i-2}}{\binom{s - 1}{s+1-i}\binom{m - s+1}{\ell-s +i-1}+\binom{s - 1}{s+2-i}\binom{m - s + 1}{\ell- s+i-2}}\\
&=\frac{(\ell-s+i-1)S(m,s,s+2-i,\ell)}{(m-s+1)T(m,s,s+2-i,\ell)}.
\end{aligned}
\end{equation}
Combining (\ref{gs3}), (\ref{gs7}) and (\ref{gs9}), we have 
\begin{equation}\label{gs9-1} 
\begin{aligned}
\frac{\binom{m-s}{\ell-s+i-2} \binom{n-s}{k-i}}{\binom{n-s}{k-i+1} \binom{m-s}{\ell-s+i-1}} &\geq \frac{|\mathcal{A}|}{|\mathcal{A}| + |g_{i}^{*}(\mathcal{A})| \binom{n-s}{k-i+1}} \frac{|\mathcal{B}|}{|\mathcal{B}| + |g_{s+2-i}^{*}(\mathcal{B})| \binom{m-s}{\ell-s+i-1}}\\
&\geq \frac{(\ell-s+i-1)(k-i+1)S(n,s,i,k)S(m,s,s+2-i,\ell)}{(m-s+1)(n-s+1)T(n,s,i,k)T(m,s,s+2-i,\ell)}.
\end{aligned}
\end{equation}

Since \(k\geq \ell, k\geq i\geq 3\) and \(\min\{m, n\}\geq 3k-3 \), we have 
\[
(m-\ell-i+2)-(k-i+1)=m-\ell-k+1\geq 2k-\ell-2> 0,\ {\rm and} 
\]
\[
(n-s-k+i)-(\ell-s+i-1)=n-\ell-k+1\geq 2k-\ell-2>0. 
\]
This implies that 
\[(m-\ell-i+2)(n-s-k+i)-(k-i+1)(\ell-s+i-1)>0.\]
Multiplying (\ref{gs22}) by \(\frac{\ell-s+i-1}{m-\ell-i+2}\) and adding it to (\ref{gs12}) yields
\begin{equation}\label{gs05}
\frac{|\mathcal{B}|}{|g_{s+2-i}^{*}(\mathcal{B})|}\leq \binom{m-s}{\ell-s+i-2}\frac{(n-s+1)(m-\ell-i+2)}{(m-\ell-i+2)(n-s-k+i)-(k-i+1)(\ell-s+i-1)}.
\end{equation}
Multiplying (\ref{gs12}) by \(\frac{k-i+1}{n-s-k+i}\) and adding it to (\ref{gs22}) yields
\begin{equation}\label{gs040}
\frac{|\mathcal{A}| }{|g_{i}^{*}(\mathcal{A})|}\leq \binom{n-s}{k-i}\frac{(m-s+1)(n-s-k+i)}{(m-\ell-i+2)(n-s-k+i)-(k-i+1)(\ell-s+i-1)}.
\end{equation}

We divide the proof into four subcases based on the relationship between \(s\) and \(i\).

{\bf Subcase 1}: \(s-4\geq i\geq 6.\) By Lemma \ref{IM1} and (\ref{gs9-1}), we have
\begin{align*}
\frac{\binom{m-s}{\ell-s+i-2} \binom{n-s}{k-i}}{\binom{n-s}{k-i+1} \binom{m-s}{\ell-s+i-1}} < \frac{(\ell-s+i-1)(k-i+1)S(n,s,i,k)S(m,s,s+2-i,\ell)}{(m-s+1)(n-s+1)T(n,s,i,k)T(m,s,s+2-i,\ell)},
\end{align*}
which yields a contradiction.  

{\bf Subcase 2}: \(s-3\leq i\leq s-1\) and \(s\leq 2i-3\). Combining  (\ref{gs05}) and (\ref{gs8}), we have 
\begin{align*}
&\ \ 1+\frac{(i-2)(m-s+1)}{(s-i+2)(m-\ell-i+3)}\\
&\leq \frac{|\mathcal{B}|}{|g_{s+2-i}^{*}(\mathcal{B})|}\cdot \binom{m-s}{\ell-s+i-2}^{-1}\\
&\leq \frac{(n-s+1)(m-\ell-i+2)}{(m-\ell-i+2)(n-s-k+i)-(k-i+1)(\ell-s+i-1)}.
\end{align*}
Since $\frac{(n-s+1)(m-\ell-i+2)}{(m-\ell-i+2)(n-s-k+i)-(k-i+1)(\ell-s+i-1)}-1=\frac{(m-s+1)(k-i+1)}{(m-\ell-i+2)(n-s-k+i)-(k-i+1)(\ell-s+i-1)}$, the above inequality is equivalent to 
\[
(i-2)\big((m-\ell-i+2)(n-s-k+i)-(k-i+1)(\ell-s+i-1)\big)\leq (s+2-i)(k-i+1)(m-\ell-i+3), 
\]
which contradicts Lemma \ref{IM2}. 

{\bf Subcase 3}: \(3 \leq i\leq 5\) and \(s\geq 2i-1\). Combining (\ref{gs040}) and (\ref{gs6}), we have
\begin{align*}
&1+\frac{(s-i)(n-s+1)}{i(n-s-k+i+1)}\\
&\leq \frac{|\mathcal{A}| }{|g_{i}^{*}(\mathcal{A})|}\cdot \binom{n-s}{k-i}^{-1}\\
&\leq \frac{(m-s+1)(n-s-k+i)}{(m-\ell-i+2)(n-s-k+i)-(k-i+1)(\ell-s+i-1)}.
\end{align*}
Since $\frac{(m-s+1)(n-s-k+i)}{(m-\ell-i+2)(n-s-k+i)-(k-i+1)(\ell-s+i-1)}-1=\frac{(n-s+1)(\ell-s+i-1)}{(m-\ell-i+2)(n-s-k+i)-(k-i+1)(\ell-s+i-1)}$, the above inequality is equivalent to 
\[
(s-i)\big((m-\ell-i+2)(n-s-k+i)-(k-i+1)(\ell-s+i-1)\big)\leq i(n-s-k+i+1)(\ell-s+i-1),
\]
which contradicts Lemma \ref{IM3}. 

It remains to determine which parameter pairs are not covered by Subcases \(1–3\). For \(s-3\leq i\leq s-1\) and \(s> 2i-3\), we have \(2i-3<s\leq i+3\). This implies \(i\leq 5\). Hence, the exceptional parameters \((s, i)\) for Subcase \(2\) are \[\{(4, 3),(5, 3),(6, 3), (6, 4), (7, 4), (8, 5)\}.\] 
The parameter \((4, 3)\) is covered by Case 3. The parameters \((5, 3),(6, 3)\) and \((7, 4)\) are covered by Subcase \(3\). Therefore, the remaining exceptional parameters are \(\{(6,4), (8,5)\}\). Through a similar analysis, the remaining exceptional parameters for Subcase \(3\) are also \(\{(6,4), (8,5)\}\). 

{\bf Subcase 4}: \((s,i)\in \{ (6, 4), (8, 5)\}.\) First, we show that 
\[g_j(\mathcal{A})= \emptyset \ {\rm for\ all}\ j\leq i-1.\]
Assume to the contrary that there exists some \(j<i\) with \(g_j(\mathcal{A})\neq \emptyset\), and take \(j\) to be minimal with this property. Then \([j]\in g_j(\mathcal{A})\) by Lemma 2.4(i). Since \(g(\mathcal{A})\) is an antichain, we deduce \([i-1]\cup\{s\}\notin g_i^*(\mathcal{A})\), thereby giving \(|g_i^*(\mathcal{A})|\le\binom{2i-3}{i-1}-1\). Combining (\ref{gs040}) with Lemma \ref{NMP1}, we have
\begin{align*}
&1+\frac{(s-i)(n-s+1)}{i(n-s-k+i+1)}+\frac{1}{|g_{i}^{*}(\mathcal{A})|}\cdot \left(\frac{n-s+1}{k-i+1}+\frac{s-i}{i}\cdot \frac{n-s+1}{n-s-k+i+1}\right)\\
&\leq \frac{|\mathcal{A}| }{|g_{i}^{*}(\mathcal{A})|}\cdot \binom{n-s}{k-i}^{-1}\\
&\leq \frac{(m-s+1)(n-s-k+i)}{(m-\ell-i+2)(n-s-k+i)-(k-i+1)(\ell-s+i-1)}.
\end{align*}
Substituting \(s=2i-2\) into the preceding inequality, we have 
{\small \begin{align*}
&\frac{(m-2i+3)(n-i-k+2)}{(m-\ell-i+2)(n-i-k+2)-(k-i+1)(\ell-i+1)}\\
&\geq \frac{1}{|g_{i}^{*}(\mathcal{A})|}\cdot \left(\frac{n-2i+3}{k-i+1}+\frac{(i-2)(n-2i+3)}{i(n-i-k+3)}\right)
+\left(1+\frac{(i-2)(n-2i+3)}{i(n-i-k+3)}\right), 
\end{align*} }
which contradicts Lemma \ref{IM4}. 

Since \(s=2i-2\), Lemma \ref{lemkl}(ii) gives \(g_i^*(\mathcal B)\ne \emptyset\). Similarly, using Lemmas \ref{IM5} and \ref{NMP1} together with (\ref{gs05}), we obtain 
\[g_j(\mathcal B)=\emptyset\ {\rm for\ every}\ j<i.\] 
Then, by the maximality of \(|\mathcal{A}||\mathcal{B}|\), it must hold that 
\[ g(\mathcal{A})=\binom{[s]}{i}\ {\rm and}\ g(\mathcal{B})=\binom{[s]}{i}.\]
This implies that
\[\mathcal{A}=\mathcal{F}(n,k,2,i-2)\ {\rm and}\ \mathcal{B}=\mathcal{F}(m,\ell,2,i-2).\]
Consequently, \(\mathcal{A}\) and \(\mathcal{B}\) are \(2\)-intersecting. Therefore, by Theorem \ref{AK97}, we have 
\[|\mathcal{A}|< \binom{n-2}{k-2}\ {\rm and}\ |\mathcal{B}|< \binom{m-2}{\ell-2}.\]
It follows that 
\[|\mathcal{A}||\mathcal{B}|<\binom{n-2}{k-2}\binom{m-2}{\ell-2},\]
which contradicts the maximality of \(|\mathcal{A}||\mathcal{B}|\). This completes the proof. \qed

\section{Acknowledgments}
The research of Qing Xiang was supported by National Key R\&D Program of China under grant  number 2025YFA1017700 and the National Natural Science Foundation of China grant number 12131011. The research of Jingjun Bao was supported by the National Natural Science Foundation of China grant number 12471313. The research of Lijun Ji was supported by the National Natural Science Foundation of China grant number 12671391.

\end{document}